\documentclass[onefignum,onetabnum]{siamart251216}

\usepackage{lipsum}
\usepackage{latexsym,amsfonts,amsmath,amssymb,mathrsfs}
\usepackage{mathtools}
\usepackage{graphicx}
\usepackage{epstopdf}
\usepackage{algorithmic}
\usepackage{enumitem}
\ifpdf
  \DeclareGraphicsExtensions{.eps,.pdf,.png,.jpg}
\else
  \DeclareGraphicsExtensions{.eps}
\fi

\newsiamremark{remark}{Remark}
\newsiamremark{hypothesis}{Hypothesis}
\crefname{hypothesis}{Hypothesis}{Hypotheses}
\crefname{pdeassumption}{assumption}{assumptions}
\Crefname{pdeassumption}{Assumption}{Assumptions}
\newsiamthm{claim}{Claim}
\newsiamremark{fact}{Fact}
\crefname{fact}{Fact}{Facts}

\newcommand{\icomp}{\mathrm{i}}
\newcommand{\rd}{\, \mathrm{d}}
\newcommand{\rK}{\mathrm{K}}

\newcommand{\bszero}{\boldsymbol{0}}
\newcommand{\bsone}{\boldsymbol{1}}
\newcommand{\bse}{\boldsymbol{e}}

\newcommand{\bsm}{\boldsymbol{m}}
\newcommand{\bsk}{\boldsymbol{k}}
\newcommand{\bsl}{\boldsymbol{\ell}}
\newcommand{\bsx}{\boldsymbol{x}}
\newcommand{\bsy}{\boldsymbol{y}}
\newcommand{\bsz}{\boldsymbol{z}}
\newcommand{\bsZ}{\boldsymbol{Z}}
\newcommand{\fraku}{\mathfrak{u}}
\newcommand{\bsgamma}{\boldsymbol{\gamma}}

\newcommand{\bsDelta}{\boldsymbol{\Delta}}
\newcommand{\EE}{\mathbb{E}}

\newcommand{\NN}{\mathbb{N}}
\newcommand{\PP}{\mathbb{P}}
\newcommand{\RR}{\mathbb{R}}
\newcommand{\ZZ}{\mathbb{Z}}
\newcommand{\Acal}{\mathcal{A}}
\newcommand{\Ecal}{\mathcal{E}}
\newcommand{\Fcal}{\mathcal{F}}
\newcommand{\Ical}{\mathcal{I}}
\newcommand{\Jcal}{\mathcal{J}}
\newcommand{\Ncal}{\mathcal{N}}

\newcommand{\Rcal}{\mathcal{R}}

\headers{Multiple lattice approximation}{Mou Cai and Takashi Goda}

\title{Multiple lattice approximation for elliptic PDEs with periodic random coefficients\thanks{\today
\funding{The work of T.G.\ is supported by JSPS KAKENHI Grant Number~JP26K22266.}}}

\author{Mou Cai\thanks{Graduate School of Engineering, The University of Tokyo, 7-3-1 Hongo, Bunkyo-ku, Tokyo 113-8656, Japan (\email{caimoumou@g.ecc.u-tokyo.ac.jp}).}
\and Takashi Goda\thanks{Graduate School of Information Science and Technology, The University of Tokyo, 7-3-1 Hongo, Bunkyo-ku, Tokyo 113-8656, Japan (\email{takashigoda@g.ecc.u-tokyo.ac.jp}).}
}

\usepackage{amsopn}

\DeclareMathOperator{\supp}{supp}

\mathtoolsset{showonlyrefs}

\ifpdf
\hypersetup{
  pdftitle={Multiple lattice approximation},
  pdfauthor={Mou Cai and Takashi Goda}
}
\fi

\begin{document}

\maketitle

% REQUIRED
\begin{abstract}
We study the approximation of high-dimensional functions in the context of uncertainty quantification for elliptic PDEs. The diffusion coefficient is a random field that is periodic in each stochastic parameter. We consider two implementations combining randomly shifted multiple lattice-based approximations with finite elements. The first uses known $\ell_p$ summability of the coefficient amplitudes to prescribe a weighted hyperbolic cross as the Fourier index set. The second selects the index set adaptively using the PDE residual, without prescribing smoothness, weights, or a summability exponent. Under $\ell_p$ summability, $0<p<1$, we obtain dimension-independent bounds on the root-mean-square error of the first implementation and the expected number of parameter-dependent PDE solves required by the second to attain a certified tolerance. Numerical experiments compare both implementations with single-lattice kernel interpolation.
\end{abstract}

% REQUIRED

% REQUIRED

%%%%%%%%%%%%%%%%%%%%%%%%%%%%%%%%%%%%%%%%%%%%%%%%%%
%%%%%%%%%%%%%%%%%%%%%%%%%%%%%%%%%%%%%%%%%%%%%%%%%%
\section{Introduction}\label{sec:intro}

We study the approximation of the solution to an elliptic partial differential equation (PDE) with a random diffusion coefficient:
\begin{align}\label{eq:PDE_model}
    -\nabla \cdot \left( a(\bsx,\omega)\nabla u(\bsx,\omega)\right)=q(\bsx)\quad \text{in $D$}, \qquad u(\bsx,\omega)=0\quad \text{on $\partial D$}.
\end{align}
Here $D\subset \RR^d$, $d\in \{1,2,3\}$, is a bounded physical domain and $\omega$ belongs to a probability space $(\Omega,\Fcal,\PP)$. Separated expansions of random fields provide parametric formulations of this problem; see, e.g., \cite{ST06,KSS12}. Following \cite{KKS20}, we consider
\begin{align}\label{eq:field_model}
    a(\bsx,\omega) = a_0(\bsx)+\frac{1}{\sqrt{6}}\sum_{j\ge 1}\sin(2\pi Y_j(\omega))\, \psi_j(\bsx),
\end{align}
where the $Y_j$ are independent and uniform on $[0,1]$. Writing $\bsy=(y_j)\in U=[0,1]^{\NN}$ gives the parametric coefficient $a(\bsx,\bsy)$ and solution $u(\bsx,\bsy)$. They are periodic in each parameter coordinate. This periodicity allows lattice sampling and Fourier approximation to be used directly \cite{DKS13,DKP22}.

Let $u_{s,h}$ denote the dimension-truncated finite element solution, where the infinite series in \eqref{eq:field_model} is truncated up to the first $s$ terms and then the finite element method with mesh size $h$ is used to solve the truncated PDE. Our problem then reduces to approximating $u_{s,h}$ well so that the dimension truncation error, the finite element error, and the approximation error are all well-balanced. For fixed $s$ and $h$, evaluating $u_{s,h}$ at a new parameter point requires solving a finite element system. A Fourier approximation of the parameter-to-solution map allows subsequent evaluations to be performed without further parameter-dependent PDE solves. The challenge is to construct this approximation from a manageable number of samples while controlling its dependence on the parameter dimension $s$.

Lattice rules form a major class of quasi-Monte Carlo (QMC) methods; see Kuo and Nuyens \cite{KN16} for a survey of QMC methods for elliptic PDEs with random coefficients. The underlying lattice point sets are attractive for approximating the parameter-to-solution map because their group structure allows multivariate Fourier information to be recovered by one-dimensional discrete Fourier transforms. Kaarnioja, Kazashi, Kuo, Nobile, and Sloan \cite{KKKNS22} developed a periodic kernel interpolation method on a single rank-1 lattice for the same PDE model. They established dimension-independent error bounds by combining parametric regularity estimates with suitable weights, while the circulant structure of the interpolation matrix permits an efficient construction of the interpolant. Subsequent developments include practical weight constructions \cite{KKS24} and multilevel extensions \cite{GGKSS26}. For a fixed single rank-1 lattice, however, Fourier coefficients aliasing imposes restrictions on the attainable worst-case approximation rates \cite{BKUV17}. Multiple rank-1 lattices offer greater flexibility by separating the prescribed frequencies across several lattice point sets \cite{K18,K19,KV19}. The authors of the present paper \cite{CG26} recently analyzed this approach in weighted Korobov spaces with general weights and proved a nearly optimal-order bound on the worst-case $L_{\infty}$ approximation error as well as that on the root-mean-square $L_2$ approximation error for a randomly shifted construction. This provides a starting point for approximating the periodic parameter dependence of $u_{s,h}$.

In this paper, we develop two implementations of multiple lattice-based approximation for the parametric PDE problem \eqref{eq:PDE_model}--\eqref{eq:field_model}. The first implementation prescribes a weighted hyperbolic cross as the Fourier index set using known $\ell_p$ summability of the coefficient amplitudes. We derive product-and-order-dependent (POD), smoothness-driven product-and-order-dependent (SPOD), and product weights from the regularity of the PDE solution. In particular, for $0<p<1$, SPOD weights give a root-mean-square parameter approximation error of order $N^{-(1/p-1/2)}$, up to a logarithmic factor, with a constant independent of $s$. Here $N$ denotes the sample count, including repeated points, and hence an upper bound on the number of parameter-dependent PDE solves.

The second implementation selects the Fourier index set adaptively using the PDE residual. The finite Fourier support of the truncated diffusion coefficient determines a finite set of candidate frequencies, from which residual marking selects indices for enlarging the current index set. Within the present PDE model, the implementation does not require a smoothness parameter, weights, or a summability exponent as inputs; it relies on the known finite element operators and ellipticity bounds for frequency selection and error certification.

A related approach is the uniform sparse FFT of K\"ammerer, Potts, and Taubert \cite{KPT22}, which builds on sparse FFT methods combining dimension-incremental frequency detection with multiple rank-1 lattices \cite{KPV21}. It uses a black-box PDE solver for dimension-incremental frequency detection within a prescribed finite candidate set and multiple rank-1 lattices for coefficient reconstruction. Its main theorem gives high-probability recovery guarantees for sparse trigonometric polynomials, with sampling bounds that depend explicitly on the parameter dimension. Our adaptive implementation generates candidate frequencies from the current index set using the finite Fourier support of the PDE operator. The residual guides selection and certifies the parameter approximation error, while the Fourier coefficients are reconstructed from sampled finite element solutions. No global frequency search domain is prescribed, and finite Fourier support of $u_{s,h}$ is not assumed. This use of operator information relates our approach to residual-based Fourier adaptivity \cite{CNV14}, adaptive stochastic Galerkin finite element methods \cite{BPRR19}, and sparse spectral solvers \cite{GI25}. It also distinguishes our setting from universal lattice-based approximation in weighted Korobov spaces using only function values \cite{PGK25}.

A central ingredient of the adaptive analysis is a conditional reconstruction estimate for index sets selected from earlier computations. Under $\ell_p$ summability, we prove almost sure termination at a prescribed parameter error tolerance and a dimension-independent bound on the expected number of parameter-dependent PDE solves. The leading algebraic dependence on the tolerance agrees with that of the prescribed SPOD construction. This count excludes the work required for residual evaluation. Combining the parameter approximation estimates with dimension truncation and finite element estimates gives total error bounds for the original PDE.

The rest of this paper is organized as follows. \Cref{sec:pre} introduces the assumptions and function spaces. \Cref{sec:multiple} presents the prescribed and adaptive implementations, and \cref{sec:error_analysis} provides their error analysis. Numerical experiments in \cref{sec:experiments} compare both implementations with the periodic kernel interpolation of \cite{KKKNS22}, followed by concluding remarks in \cref{sec:conclusions}.

%%%%%%%%%%%%%%%%%%%%%%%%%%%%%%%%%%%%%%%%%%%%%%%%%%
%%%%%%%%%%%%%%%%%%%%%%%%%%%%%%%%%%%%%%%%%%%%%%%%%%
\section{Preliminaries}\label{sec:pre}
Throughout this paper, let $\ZZ$ denote the set of integers and $\NN$ the set of positive integers. Boldface lowercase letters, such as $\bsx$ and $\bsy$, represent vectors or sequences (e.g., $\bsx\in D$ and $\bsy=(y_1,\ldots,y_s)\in [0,1]^s$) whose dimensions are clear from the context unless otherwise stated. For $s\in\NN$, we write $\{1{:}s\}=\{1,\ldots,s\}$, and set $\{1{:}\infty\}=\NN$. For $s\in\NN\cup\{\infty\}$ and $\fraku\subseteq\{1{:}s\}$, we denote the complement of $\fraku$ by $-\fraku=\{1{:}s\}\setminus\fraku$. For a vector or sequence $\bsy=(y_j)_{j\in\{1{:}s\}}$, $\bsy_{\fraku}=(y_j)_{j\in\fraku}$ denotes the components indexed by $\fraku$. We also write $(\bsy_{\fraku},\bszero)$ for the vector or sequence indexed by $\{1{:}s\}$ whose $j$-th component is $y_j$ if $j\in\fraku$ and $0$ otherwise.

%%%%%%%%%%%%%%%%%%%%%%%%%%%%%%%%%%%%%%%%%%%%%%%%%%
\subsection{Assumptions}\label{subsec:assumptions}
Let $D\subset \RR^d$, $d\in \{1,2,3\}$, be a bounded Lipschitz domain, and let $q\in H^{-1}(D)$, the dual space of $H_0^1(D)$. As in \cite[Section~4]{KKKNS22}, we consider the following assumptions on the coefficient in \eqref{eq:field_model} and the domain $D$.
\begin{enumerate}[label=(A\arabic*),ref=(A\arabic*)]
    \item\label[pdeassumption]{ass:A1} 
    $a_0,\psi_j\in L_\infty(D)$ for all $j \ge 1$, and $\sum_{j \ge 1} \|\psi_j\|_{L_{\infty}(D)} < \infty$.
    \item\label[pdeassumption]{ass:A2}
    There are known constants $0<a_{\min}\le a_{\max}<\infty$ such that $a_{\min}\le a(\bsx,\bsy)\le a_{\max}$ for almost every $\bsx\in D$ and every $\bsy\in U$.
    \item\label[pdeassumption]{ass:A3}
    For some $p\in(0,1)$, $\sum_{j \ge 1}\|\psi_j\|_{L_{\infty}(D)}^p<\infty$.
    \item\label[pdeassumption]{ass:A4} 
    $a_0\in W^{1,\infty}(D)$ and $\sum_{j \ge 1}\|\psi_j\|_{W^{1,\infty}(D)}<\infty$, where
    \[ \|v\|_{W^{1,\infty}(D)} \coloneqq \max\{\|v\|_{L_{\infty}(D)}, \|\nabla v\|_{L_{\infty}(D)}\}.\]
    \item\label[pdeassumption]{ass:A5}
    $\|\psi_1\|_{L_{\infty}(D)}\ge \|\psi_2\|_{L_{\infty}(D)}\ge\cdots$.
    \item\label[pdeassumption]{ass:A6}
    $D$ is a bounded convex polyhedron with planar faces.
\end{enumerate}
\Crefrange{ass:A1}{ass:A3} provide the basic setting for the parameter approximation analysis. We also use \cref{ass:A5} in the dimension truncation analysis, and \cref{ass:A4,ass:A6} in the spatial error analysis. Parameters with $\psi_j=0$ may be omitted.

%%%%%%%%%%%%%%%%%%%%%%%%%%%%%%%%%%%%%%%%%%%%%%%%%%
\subsection{Spatial function spaces and finite elements}\label{subsec:FE}
We first consider real-valued functions. Put $V=H_0^1(D)$ and equip it with the inner product and norm
\[  \langle v,w\rangle_V = \int_D \nabla v\cdot\nabla w\rd\bsx, \qquad \|v\|_V=\|\nabla v\|_{L_2(D)}.
\]
Let $c_D>0$ be a known Poincar\'{e} constant, so that $\|v\|_{L_2(D)}\le c_D\|v\|_V$ for all $v\in V$. The topological dual $V^*=H^{-1}(D)$ consists of all bounded linear functionals on $V$. We write $\langle q,v\rangle_{V^*,V}=q(v)$ for the duality pairing and equip $V^*$ with the norm
\[  \|q\|_{V^*} = \sup_{v\in V\setminus\{0\}} \frac{|\langle q,v\rangle_{V^*,V}|}{\|v\|_V}.  \]
For $q\in L_2(D)$, this pairing is
\[  \langle q,v\rangle_{V^*,V} = \langle q,v\rangle_{L_2(D)} = \int_D q(\bsx)v(\bsx)\rd\bsx.  \]
For each $\bsy\in U$, the weak formulation of \eqref{eq:PDE_model} is to find $u(\cdot,\bsy)\in V$ such that
\[  \int_D a(\bsx,\bsy)\nabla u(\bsx,\bsy)\cdot\nabla v(\bsx) \rd\bsx = \langle q,v\rangle_{V^*,V}, \qquad \text{for all $v\in V$}. \]
Under \cref{ass:A1,ass:A2}, the Lax--Milgram lemma gives a unique solution satisfying $\|u(\cdot,\bsy)\|_V\le\|q\|_{V^*}/a_{\min}$ for all $\bsy\in U$.

For $s\in\NN$, we write $U_s=[0,1]^s$. We equip $U$ with the product of the uniform probability measures on $[0,1]$, and use Lebesgue measure on $U_s$. For $\bsy\in U_s$, let $(\bsy,\bszero)=(y_1,\ldots,y_s,0,0,\ldots)\in U$. The truncated coefficient and solution are
\begin{align*}
    a_s(\bsx,\bsy) = a_0(\bsx) +\frac{1}{\sqrt{6}}\sum_{j=1}^{s}\sin(2\pi y_j)\,\psi_j(\bsx),\qquad u_s(\cdot,\bsy) = u(\cdot,(\bsy,\bszero)).
\end{align*}
Since $a_s(\bsx,\bsy)=a(\bsx,(\bsy,\bszero))$, the bounds $a_{\min},a_{\max}$ in \cref{ass:A2} remain valid for $a_s$. Let $V_h\subset V$ be a finite-dimensional conforming finite element space independent of $\bsy$. For each $\bsy\in U_s$, define $u_{s,h}(\cdot,\bsy)\in V_h$ by
\[  \int_D a_s(\bsx,\bsy)\nabla u_{s,h}(\bsx,\bsy) \cdot\nabla v_h(\bsx)\rd\bsx = \langle q,v_h\rangle_{V^*,V}, \qquad \text{for all $v_h\in V_h$}. \]
The same \emph{a priori} bound holds for $u_{s,h}$. Functions on $U_s$ are extended to $U$ independently of the remaining coordinates.

For Fourier analysis, we use the complexifications of $V$ and $V_h$, retaining the same notation. Inner products are taken to be linear in the first argument, and $V^*$ is then understood as the space of bounded antilinear functionals on $V$. Accordingly, the preceding weak formulations are interpreted with conjugated test functions. The PDE solutions remain real-valued.

%%%%%%%%%%%%%%%%%%%%%%%%%%%%%%%%%%%%%%%%%%%%%%%%%%
\subsection{Weighted Korobov spaces}\label{subsec:korobov}

Let $s\in\NN$, $\alpha>1/2$, and $\bsgamma=(\gamma_{\fraku})_{\fraku\subset\NN, |\fraku|<\infty}$ be a set of positive weights with $\gamma_{\emptyset}=1$, modeling the relative importance of each subset of variables \cite{SW98}. For $\bsk\in \ZZ^s$, put $\supp(\bsk)=\{j\in \{1{:}s\}\mid k_j\ne 0\}$ and define
\[ r_{\alpha,\bsgamma}(\bsk)=\gamma_{\supp(\bsk)}^{-1}\prod_{j\in \supp(\bsk)}|k_j|^{\alpha},\qquad \widehat{f}(\bsk) = \int_{U_s}f(\bsy)\, e^{-2\pi \icomp \bsk\cdot \bsy} \rd \bsy.\]
Empty products are set to $1$. In the convention of \cite{CG26}, the weighted Korobov space $H_{s,\alpha,\bsgamma}$ consists of the periodic functions $f\in L_2(U_s)$ with the following norm finite:
\begin{align}\label{eq:Korobov_norm}
    \|f\|_{H_{s,\alpha,\bsgamma}}^{2} = \sum_{\bsk\in \ZZ^s}r_{\alpha,\bsgamma}(\bsk)^2 |\widehat{f}(\bsk)|^2.
\end{align} 
It follows from the Cauchy--Schwarz inequality that 
\[ \sum_{\bsk\in \ZZ^s}|\widehat{f}(\bsk)|\le \|f\|_{H_{s,\alpha,\bsgamma}}\left( \sum_{\fraku\subseteq \{1{:}s\}}\gamma_{\fraku}^2 \left[ 2\zeta(2\alpha)\right]^{|\fraku|} \right)^{1/2}, \]
where $\zeta$ denotes the Riemann zeta function. The last sum is finite for fixed $s$. We use the continuous periodic representative defined by the absolutely and uniformly convergent Fourier series, so all point evaluations below are well-defined.

For integer $\alpha$, the norm also has the mixed derivative representation
\[ \|f\|_{H_{s,\alpha,\bsgamma}}^2 = \sum_{\fraku\subseteq \{1{:}s\}}\frac{1}{(2\pi)^{2\alpha|\fraku|}\gamma_\fraku^2}\int_{[0,1]^{|\fraku|}}\left| \int_{[0,1]^{s-|\fraku|}}\frac{\partial^{\alpha|\fraku|}}{\prod_{j\in \fraku}\partial y_j^{\alpha}}f(\bsy)\rd \bsy_{-\fraku}\right|^2 \rd \bsy_{\fraku}.\]
Here, $\bsy_{\fraku}$ contains the active coordinates, $\bsy_{-\fraku}$ the remaining ones, and derivatives are understood in the weak sense on the periodic domain. Integration removes Fourier frequencies outside $\fraku$; differentiation removes those with a zero component in $\fraku$. Thus, Parseval’s identity gives exactly the terms with support $\fraku$ in \eqref{eq:Korobov_norm}. For $\fraku=\emptyset$, the corresponding term is $|\int_{U_s}f(\bsy)\rd \bsy|^2$. For spatially dependent functions, we use 
\[ \|v\|_{L_2(D;H_{s,\alpha,\bsgamma})}^2 = \int_{D}\|v(\bsx,\cdot)\|_{H_{s,\alpha,\bsgamma}}^2 \rd \bsx = \sum_{\bsk\in \ZZ^s}r_{\alpha,\bsgamma}(\bsk)^2\|\widehat{v}(\cdot, \bsk)\|_{L_2(D)}^2,\]
where, for almost every $\bsx\in D$,
\[ \widehat{v}(\bsx,\bsk) = \int_{U_s}v(\bsx,\bsy)\, e^{-2\pi \icomp \bsk\cdot \bsy} \rd \bsy. \]

For a real number $M\ge 1$, define the weighted hyperbolic cross
\begin{align}\label{eq:hyperbolic_cross}
    \Acal_{s,\alpha,\bsgamma}(M) = \left\{ \bsk\in \ZZ^s \mid r_{\alpha,\bsgamma}(\bsk)\le M\right\}.
\end{align}
For any $\lambda>1/\alpha$, let
\[ S_{s,\alpha,\bsgamma}(\lambda) = \sum_{\bsk\in \ZZ^s} \frac{1}{r_{\alpha,\bsgamma}(\bsk)^{\lambda}}= \sum_{\fraku\subseteq \{1{:}s\}}\gamma_{\fraku}^{\lambda}\left[ 2\zeta(\alpha\lambda)\right]^{|\fraku|}. \]
Writing $f_{\Ical}=\sum_{\bsk\in \Ical}\widehat{f}(\bsk)e^{2\pi \icomp \bsk\cdot \bsy}$ for a finite set $\Ical\subset \ZZ^s$, we have
\begin{align}\label{eq:size_and_L2_error}
    \left| \Acal_{s,\alpha,\bsgamma}(M)\right| \le M^{\lambda}S_{s,\alpha,\bsgamma}(\lambda),\qquad \|f-f_{\Acal_{s,\alpha,\bsgamma}(M)}\|_{L_2(U_s)}\le \frac{\|f\|_{H_{s,\alpha,\bsgamma}}}{M}.
\end{align}
The first bound follows from \cite[Lemma~2.4]{CG26}. For the second, Parseval's identity gives
\begin{align*}
    \|f-f_{\Acal_{s,\alpha,\bsgamma}(M)}\|_{L_2(U_s)}^2 = \sum_{\bsk\notin\Acal_{s,\alpha,\bsgamma}(M)}|\widehat{f}(\bsk)|^2 \le \frac{\|f\|_{H_{s,\alpha,\bsgamma}}^2}{M^2}.
\end{align*}

To compare our convention with that of \cite{KKKNS22}, set
\[ \alpha_{\rK}=2\alpha, \qquad \gamma_{\fraku}^{\rK}=\gamma_{\fraku}^2, \qquad \lambda_{\rK}=\lambda/2,\qquad M_{\rK}=M^2. \]
The Fourier weight in \cite{KKKNS22} then equals our $r_{\alpha,\bsgamma}(\bsk)^2$, so the two norms coincide. For $\alpha\in\NN$, the mixed derivative order $\sigma=\alpha_{\rK}/2$ in \cite{KKKNS22} equals $\alpha$ here. These relations match the normalization conventions. The weights used for the two approximation methods are optimized separately.

%%%%%%%%%%%%%%%%%%%%%%%%%%%%%%%%%%%%%%%%%%%%%%%%%%
%%%%%%%%%%%%%%%%%%%%%%%%%%%%%%%%%%%%%%%%%%%%%%%%%%
\section{Multiple lattice-based approximation}\label{sec:multiple}
Here we construct a finite Fourier approximation of $u_{s,h}$ from sampled finite element solutions. The two implementations use the same multiple lattice-based reconstruction and differ in how the Fourier index set is selected. The truncation dimension $s$ and the finite element space $V_h$ are fixed throughout this section.  

%%%%%%%%%%%%%%%%%%%%%%%%%%%%%%%%%%%%%%%%%%%%%%%%%%
\subsection{First implementation: prescribed index set}\label{subsec:first}
The first implementation uses the prescribed weighted hyperbolic cross $\Ical=\Acal_{s,\alpha,\bsgamma}(M)$. The smoothness parameter $\alpha$ and weights $\bsgamma$ are chosen using known summability information on the coefficient amplitudes, as described in \cref{sec:error_analysis}. We formulate the reconstruction for an arbitrary nonempty finite set $\Ical\subset\ZZ^s$, so that it can also be used in the adaptive implementation in \cref{subsec:second}.

Write $T=|\Ical|$ and 
\[ N_{\Ical} = \max_{1\le j\le s}\left( \max_{\bsk\in \Ical}k_j-\min_{\bsk\in \Ical}k_j\right).\]
For a prime $n$ and a nonzero $\bsz\in \{0,1,\ldots,n-1\}^s$, we define the rank-1 lattice point set $P_{n,\bsz}$ and its dual lattice $P^{\perp}_{n,\bsz}$ by
\[ P_{n,\bsz}=\left\{ \left\{ \frac{i\bsz}{n}\right\} \,\middle|\, 0\le i<n \right\}, \qquad P^{\perp}_{n,\bsz}=\left\{ \bsl\in \ZZ^s \mid \bsl\cdot \bsz\equiv 0 \pmod n\right\},\]
respectively, where $\{\cdot\}$ denotes the component-wise fractional part. Fix $c_{\mathrm{lat}}>1$ and $0<\delta<1$. If $T\ge 2$, choose the smallest prime $n$ and the number of lattices $L$ by
\begin{align}\label{eq:number_of_points_and_lattices}
    n>\max\left\{ N_{\Ical}, c_{\mathrm{lat}}(T-1)\right\},\qquad L=\left\lceil \frac{\log(T/\delta)}{\log c_{\mathrm{lat}}}\right\rceil.
\end{align} 

Draw $\bsz_1,\ldots,\bsz_L$ independently and uniformly from $\{0,1,\ldots,n-1\}^s\setminus \{\bszero\}$. For each $t\in \{1,\ldots,L\}$, we set
\[ \Ical_t = \left\{ \bsk\in \Ical \mid \bsk\cdot \bsz_t\not\equiv \bsm\cdot \bsz_t \pmod n\quad \text{for all $\bsm\in \Ical\setminus \{\bsk\}$}\right\}. \]
We accept the collection $\bsz_1,\ldots,\bsz_L$ if 
\begin{align}\label{eq:covering}
    G=\left\{ \bigcup_{t=1}^{L}\Ical_t = \Ical\right\}
\end{align}
holds; otherwise we redraw the whole collection. This test uses integer residues and requires no function evaluations. We prove that $\PP(G)\ge 1-\delta$ later in \cref{lem:prob_bound_covering}. For $T=1$, taking $n=2$ and $L=1$ automatically satisfies the covering condition.

For an accepted collection, we form the disjoint partition
\[ \widetilde{\Ical}_1=\Ical_1,\qquad \widetilde{\Ical}_t=\Ical_t \setminus \bigcup_{r<t}\Ical_r,\quad 2\le t\le L. \]
Let $t(\bsk)\in \{1,\ldots,L\}$ be the unique index such that $\bsk\in \widetilde{\Ical}_{t(\bsk)}$. Every frequency in $\Ical$ is assigned to its first eligible lattice in this way. For $\Ical=\Acal_{s,\alpha,\bsgamma}(M)$, these sets are denoted by $\Acal_{s,t}$ and $\widetilde{\Acal}_{s,t}$, omitting the subscripts $\alpha$ and $\bsgamma$.

Draw a common uniform shift $\bsDelta\in U_s$, independently of $n$ and $\bsz_1,\ldots,\bsz_L$, and put $\bsy_{i,\bsDelta}^{(t)}=\{i\bsz_t/n+\bsDelta\}$. With $N_1=Ln$, we approximate $f\in H_{s,\alpha,\bsgamma}$ by
\begin{align}\label{eq:multiple_lattice}
    A_{N_1,\bsDelta,\Ical}^{\mathrm{mult}}f (\bsy) = \sum_{\bsk\in \Ical}\widehat{f}_{N_1,\bsDelta,\Ical}^{\mathrm{mult}}(\bsk)\, e^{2\pi \icomp \bsk\cdot \bsy},
\end{align}
with, for all $\bsk\in \Ical$,
\[ \widehat{f}_{N_1,\bsDelta,\Ical}^{\mathrm{mult}}(\bsk) = \sum_{t=1}^{L}\bsone_{\bsk\in \widetilde{\Ical}_t}\frac{1}{n}\sum_{i=0}^{n-1}f(\bsy_{i,\bsDelta}^{(t)})\, e^{-2\pi \icomp \bsk\cdot \bsy_{i,\bsDelta}^{(t)}}. \]
Each coefficient $\widehat{f}(\bsk)$ is approximated by one randomly shifted rank-1 lattice point set. The operator reproduces every trigonometric polynomial
supported in $\Ical$. 

For $B\in \NN$, draw independent uniform shifts $\bsDelta_1,\ldots,\bsDelta_B$, independently of the accepted lattice collection. Each shift is shared by all $L$ lattices. Using the same accepted collection for all shifts, define
\[  A_{N,\Ical}^{\mathrm{mult},B}f(\bsy) = \frac{1}{B}\sum_{b=1}^{B}A_{N_1,\bsDelta_b,\Ical}^{\mathrm{mult}}f (\bsy),\qquad N=BN_1=BLn.\]
For the PDE solution, the same formulas are interpreted in $V_h$: each sample is $u_{s,h}(\cdot,\bsy)$ and each reconstructed Fourier coefficient belongs to $V_h$. The prescribed implementation uses $B=1$, so $N=Ln$. The averaged reconstruction is used in the adaptive implementation. The sample count $N$ includes repeated points. Reusing shared sample values can reduce the number of parameter-dependent PDE solves.

For a fixed accepted collection $\bsz_1,\ldots,\bsz_L$, we measure the quality of $A_{N,\Ical}^{\mathrm{mult},B}$ by its randomized worst-case $L_2$ error,
\[ \mathrm{err}_2^{\mathrm{rand}}(A_{N,\Ical}^{\mathrm{mult},B}, H_{s,\alpha,\bsgamma}) = \sup_{\|f\|_{H_{s,\alpha,\bsgamma}}\le 1}\left( \EE_{\bsDelta_1,\ldots,\bsDelta_B}\|f-A_{N,\Ical}^{\mathrm{mult},B}f\|_{L_2(U_s)}^2\right)^{1/2}. \]
The expectation is taken only with respect to the shifts. Expectations that also average over the accepted lattice collection will be stated explicitly.

%%%%%%%%%%%%%%%%%%%%%%%%%%%%%%%%%%%%%%%%%%%%%%%%%%
\subsection{Second implementation: adaptive index set}\label{subsec:second}

The second implementation selects the Fourier index set $\Ical$ using the PDE residual and reconstructs the coefficients by the multiple lattice-based operator introduced in \cref{subsec:first}. The inputs are the coefficient functions $a_0,\psi_1,\ldots,\psi_s$, the forcing term $q$, the fixed finite element space $V_h$, the known constants $a_{\min},a_{\max},c_D$, and the tolerance $\varepsilon$. No smoothness parameter, weights, or summability exponent is prescribed.

\subsubsection{Fourier coefficients of the residual}\label{subsubsec:residual}
The frequency selection uses the finite Fourier support of the truncated diffusion coefficient. Let $\bse_j$ denote the $j$-th coordinate vector in $\ZZ^s$. Writing each sine function in complex exponentials gives
\begin{align}\label{eq:coefficient_fourier}
    a_s(\bsx,\bsy) = a_0(\bsx)+\frac{1}{2\icomp \sqrt{6}}\sum_{j=1}^{s}\psi_j(\bsx)\left( e^{2\pi \icomp y_j}-e^{-2\pi \icomp y_j}\right).
\end{align}
Thus, the Fourier support of $a_s$ with respect to $\bsy$ is contained in $\{\bszero,\pm\bse_1,\ldots,\pm\bse_s\}$. Multiplication by $e^{\pm 2\pi \icomp y_j}$ shifts a Fourier index by $\pm \bse_j$. This determines which frequencies can appear in the residual of a finite Fourier approximation.

Let $\Ical\subset\ZZ^s$ be finite with $\bszero\in\Ical$, and consider a computed approximation
\[  v_h(\cdot,\bsy) = \sum_{\bsk\in\Ical} v_{h,\bsk}\, e^{2\pi\icomp\bsk\cdot\bsy}, \qquad v_{h,\bsk}\in V_h.  \]
We set $v_{h,\bsk}=0$ for $\bsk\notin\Ical$. We also write $u_{s,h,\Ical}$ for the exact Fourier truncation of $u_{s,h}$ to $\Ical$. For such a trigonometric polynomial, the parameter energy norm satisfies
\[  \|v_h\|_{L_2(U_s;V)}^2 = \int_{U_s}\|v_h(\cdot,\bsy)\|_V^2\rd\bsy = \sum_{\bsk\in\Ical}\|v_{h,\bsk}\|_V^2.  \]

Let $V_h^*$ denote the space of bounded antilinear functionals on $V_h$, equipped with the dual norm induced by $\|\cdot\|_V$. For each $\bsy\in U_s$, define the residual $\Rcal(v_h;\bsy)\in V_h^*$ of the finite element weak formulation by
\[
\langle \Rcal(v_h; \bsy), w_h\rangle_{V_h^*,V_h} = \langle q, w_h\rangle_{V^*,V}
- \int_D a_s(\bsx,\bsy) \nabla v_h(\bsx,\bsy) \cdot \overline{\nabla w_h(\bsx)}\rd\bsx, \qquad w_h\in V_h.
\]
Here $w_h$ is an arbitrary spatial finite element test function, independent of $\bsy$, and the brackets denote duality pairings as in \cref{subsec:FE}. In particular, the finite element solution satisfies $\Rcal(u_{s,h};\bsy)=0$.

The Fourier coefficients $R_{\bsk}(v_h)\in V_h^*$ of this residual are defined by
\[  \langle R_{\bsk}(v_h),w_h\rangle_{V_h^*,V_h} = \int_{U_s} \langle \Rcal(v_h;\bsy),w_h\rangle_{V_h^*,V_h} e^{-2\pi\icomp\bsk\cdot\bsy}\rd\bsy, \qquad w_h\in V_h.  \]
Substituting \eqref{eq:coefficient_fourier} and the Fourier expansion of $v_h$ gives
\begin{align}
\langle R_{\bsk}(v_h),w_h\rangle_{V_h^*,V_h} & = \bsone_{\bsk=\bszero}\langle q,w_h\rangle_{V^*,V} - \int_D a_0 \nabla v_{h,\bsk}\cdot\overline{\nabla w_h} \rd\bsx \notag\\
& \quad - \frac{1}{2\icomp\sqrt{6}}\sum_{j=1}^s \int_D\psi_j \nabla\left( v_{h,\bsk-\bse_j} - v_{h,\bsk+\bse_j} \right) \cdot\overline{\nabla w_h}\rd\bsx.
\label{eq:residualcoeff}
\end{align}
The forcing term contributes only to the zero frequency because it is independent of $\bsy$. Since the coefficients of $v_h$ vanish outside $\Ical$, the residual coefficients vanish outside
\[  \Ncal(\Ical) = \Ical \cup \bigcup_{j=1}^s(\Ical+\bse_j) \cup \bigcup_{j=1}^s(\Ical-\bse_j).  \]
Consequently, $\Ncal(\Ical)\setminus\Ical$ provides a finite
set of candidate frequencies for enlarging the current index set.

The size of each residual coefficient is measured by
\[  \|R_{\bsk}(v_h)\|_{V_h^*} = \sup_{w_h\in V_h\setminus\{0\}} \frac{|\langle R_{\bsk}(v_h),w_h\rangle_{V_h^*,V_h}|}{\|w_h\|_V}.  \]
To evaluate this norm, let $z_{\bsk}\in V_h$ be the Riesz representative determined by
\begin{align}\label{eq:Riesz}
\langle z_{\bsk},w_h\rangle_V = \int_D\nabla z_{\bsk}\cdot\overline{\nabla w_h}\rd\bsx = \langle R_{\bsk}(v_h),w_h\rangle_{V_h^*,V_h}, \qquad w_h\in V_h.
\end{align}
Then $\|R_{\bsk}(v_h)\|_{V_h^*}=\|z_{\bsk}\|_V$ holds. All these linear systems use the same parameter-independent reference stiffness matrix; their computation requires no additional evaluations of $u_{s,h}$ and is counted separately from the parameter-dependent PDE solves.

Define the residual indicator by
\begin{align}\label{eq:eta}
\eta(v_h) = \frac{1}{a_{\min}} \left( \sum_{\bsk\in\Ncal(\Ical)} \|R_{\bsk}(v_h)\|_{V_h^*}^2 \right)^{1/2}.
\end{align}
As shown in \cref{prop:residual} below, this indicator satisfies
\[  \|u_{s,h}-v_h\|_{L_2(U_s;V)} \le\eta(v_h), \qquad \|u_{s,h}-v_h\|_{L_2(D\times U_s)} \le c_D\eta(v_h).  \]
Therefore, $c_D\eta(v_h)$ certifies the parameter approximation error in $L_2(D\times U_s)$ for the fixed finite element space $V_h$.

\subsubsection{Residual marking and the adaptive algorithm}\label{subsubsec:marking}
Choose $0<\tau<a_{\min}/a_{\max}$. We select a set $\Jcal$ with $\Ical\subseteq \Jcal\subseteq \Ncal(\Ical)$ by adding the smallest possible number of indices from $\Ncal(\Ical)\setminus \Ical$ such that
\begin{align}\label{eq:mark}
    \sum_{\bsk\in \Jcal}\|R_{\bsk}(v_h)\|_{V_h^*}^2 \ge (1-\tau^2) \sum_{\bsk\in \Ncal(\Ical)}\|R_{\bsk}(v_h)\|_{V_h^*}^2.
\end{align}
This can be achieved by sorting the candidate frequencies in non-increasing order of $\|R_{\bsk}(v_h)\|_{V_h^*}$ and adding them until \eqref{eq:mark} holds. If \eqref{eq:mark} already holds with $\Jcal=\Ical$, no new frequency is added. The new coefficients on $\Jcal$ are obtained from the reconstructed trigonometric polynomial
\[  \widetilde{v}_h(\bsx,\bsy) = \left[ A_{N,\Jcal}^{\mathrm{mult},B}(u_{s,h}(\bsx,\cdot))\right](\bsy).  \]
The residual is used for selection and stopping, while the coefficient update uses sampled PDE solutions.

The adaptive computation proceeds in stages, each reducing a known energy error bound by a factor of two. For a prescribed $L_2(D\times U_s)$ tolerance $\varepsilon > 0$, put $\varepsilon_v=\varepsilon/c_D$ and define
\[ E_0=\eta(0)=\frac{\|q|_{V_{h}}\|_{V_h^*}}{a_{\min}},\qquad E_j=2^{-j}E_0. \]
We start with $v_{h,0}=0$ and $\Ical_0=\{\bszero\}$. If $E_0\le \varepsilon_v$, we return the zero approximation with the error certificate $c_DE_0$. At stage $j$, the preceding approximation satisfies
\[ \|u_{s,h}-v_{h,j-1}\|_{L_2(U_s;V)}\le E_{j-1}. \]
Write $E=E_{j-1}$, so that the new stage level is $E_j=E/2$. Each attempt at this stage starts from $v_{h}=v_{h,j-1}$ and $\Ical=\Ical_{j-1}$. We accept the current trigonometric polynomial as $v_h^*$ when
\begin{align}\label{eq:acceptance}
    \eta(v_h)\le \frac{E}{8}=\frac{E_j}{4}.
\end{align}
The stricter acceptance threshold leaves room for the coefficient deletion at the end of the stage. If \eqref{eq:acceptance} is not satisfied, we update the approximation by marking, reconstruction, and stabilization as follows. 

\paragraph{Marking} We fix
\[  \tau=\frac{a_{\min}}{2a_{\max}},\qquad \kappa=\frac{a_{\max}}{a_{\min}+a_{\max}}. \] 
As proven in \cref{lem:projection} below, this choice gives
\[ \|u_{s,h}-u_{s,h,\Jcal}\|_{L_2(U_s;V)} \le \kappa\, \|u_{s,h}-v_h\|_{L_2(U_s;V)} \]
whenever $\Jcal$ satisfies \eqref{eq:mark}. Thus, the exact Fourier truncation error after marking is at most $\kappa$ times the current approximation error.

\paragraph{Reconstruction}
To control the additional error from reconstructing the Fourier coefficients, we average $B$ independent shifts, where
\begin{align}\label{eq:adaptive_parameters}
    B = \max\left\{1,\left\lceil\frac{2\kappa^2}{1-\kappa^2}\right\rceil\right\}, \qquad \rho = (1+B^{-1})\kappa^2 \le \frac{1+\kappa^2}{2} < 1.
\end{align}
At each reconstruction on $\Jcal$, draw a fresh accepted collection with $c_{\mathrm{lat}}=4$ and $\delta=1/2$, followed by $B$ independent uniform shifts. Fresh independent randomness is used for every reconstruction, and the accepted collection is shared by the $B$ shifts. As shown below, $\rho$ bounds the conditional contraction of the squared energy error.

\paragraph{Stabilization}
Each reconstructed trigonometric polynomial $\widetilde{v}_h$ is stabilized by
\begin{align}\label{eq:stabilize}
v_h = v_{h,j-1} + \min\left\{ 1, \frac{E}{\|\widetilde{v}_h-v_{h,j-1}\|_{L_2(U_s;V)}} \right\} (\widetilde{v}_h-v_{h,j-1}), \end{align}
with $v_h=\widetilde v_h$ when the denominator is zero. This is the energy-norm projection onto the closed ball of radius $E$ centered at $v_{h,j-1}$. We replace $\Ical$ by $\Jcal$ and test the acceptance condition again.

To limit the number of successive updates in one attempt, we allow at most
\begin{align}\label{eq:restart_limit}
    K = \left\lceil \frac{\log(128(a_{\max}/a_{\min})^2)}{\log(1/\rho)} \right\rceil
\end{align}
updates. As shown below, this choice gives each attempt conditional success probability at least $1/2$. If no approximation has been accepted after $K$ updates, we restart from $v_{h,j-1}$ and $\Ical_{j-1}$ with fresh randomness, discarding the current approximation and the indices added during that attempt. All samples used in unsuccessful attempts are counted.

\begin{algorithm}[tbp]
\caption{Residual-adaptive multiple lattice approximation}
\label{alg:adaptive}
\textbf{Input:}
$a_0,\psi_1,\ldots,\psi_s$, $q$, $V_h$, $a_{\min},a_{\max},c_D$, and $\varepsilon>0$. Use the parameters $\tau$, $B$, and $K$ specified in the main text.

\textbf{Output:} $u^{\mathrm{ad}}_{s,h,\varepsilon}$ and a certificate $\Ecal\le\varepsilon$ for its $L_2(D\times U_s)$ error relative to $u_{s,h}$.

\begin{enumerate}[label=\arabic*.,ref=\arabic*,leftmargin=*,itemsep=3pt,topsep=4pt,parsep=0pt]
\item
Set $j=0$, $v_{h,0}=0$, $\Ical_0=\{\bszero\}$, and $\Ecal_0=c_DE_0$.
\item\label{algstep:stage} 
If $E_j\le\varepsilon_v$, return $v_{h,j}$ and $\Ecal_j$. Otherwise, set $j=j+1$, $E=E_{j-1}$, and $E_j=E/2$.
\item\label{algstep:attempt}
Set $v_h=v_{h,j-1}$, $\Ical=\Ical_{j-1}$, and $m=0$.
\item\label{algstep:check}
If $\eta(v_h)\le E/8$, go to Step~\ref{algstep:deletion}. Otherwise, if $m=K$, restart at Step~\ref{algstep:attempt}.
\item
Choose a smallest enlargement $\Jcal$ by \eqref{eq:mark} and compute $\widetilde v_h=A_{N,\Jcal}^{\mathrm{mult},B}u_{s,h}$ using a fresh accepted collection and $B$ fresh shifts.
\item
Set $v_h$ by \eqref{eq:stabilize}, $\Ical=\Jcal$, and $m=m+1$. Return to Step~\ref{algstep:check}.
\item\label{algstep:deletion}
Set $v_h^*=v_h$. Apply the minimal deletion rule \eqref{eq:deletion}, retaining $\bszero$, to obtain $(v_{h,j},\Ical_j)$, and record $\Ecal_j$ by \eqref{eq:recorded_bound}. Return to Step~\ref{algstep:stage}.
\end{enumerate}
\end{algorithm}

After accepting $v_h^*$, choose a smallest set $\Ical_j\subseteq\Ical$ containing $\bszero$, and let $v_{h,j}$ be the Fourier truncation of $v_h^*$ to $\Ical_j$, subject to
\begin{align}\label{eq:deletion}
    \|v_h^*-v_{h,j}\|_{L_2(U_s;V)} \le E_j/2.
\end{align}
The acceptance condition and the deletion bound give the recorded certificate
\begin{align}\label{eq:recorded_bound}
\Ecal_j &= c_D\left[\eta(v_h^*)+\|v_h^*-v_{h,j}\|_{L_2(U_s;V)}\right] \le \frac{3}{4}c_DE_j.
\end{align}
In particular, $\|u_{s,h}-v_{h,j}\|_{L_2(U_s;V)} \le (3/4)E_j\le E_j$, so $E_j$ is a valid energy error bound for the next stage. If $E_j\le\varepsilon_v$, we return $v_{h,j}$ with certificate $\Ecal_j$; otherwise we proceed to stage $j+1$. The final output is denoted by $u_{s,h,\varepsilon}^{\mathrm{ad}}$. The norms in \eqref{eq:stabilize} and \eqref{eq:deletion} are evaluated from finite sums of Fourier-coefficient energy norms. For a real-valued implementation, frequencies may be added and removed in conjugate pairs, changing only cardinality constants. The proposed residual-adaptive multiple lattice-based approximation is summarized in \cref{alg:adaptive}.

%%%%%%%%%%%%%%%%%%%%%%%%%%%%%%%%%%%%%%%%%%%%%%%%%%
%%%%%%%%%%%%%%%%%%%%%%%%%%%%%%%%%%%%%%%%%%%%%%%%%%
\section{Error analysis}\label{sec:error_analysis}

In this section, we first analyze the multiple lattice-based reconstruction for an arbitrary finite index set. These estimates lead to error bounds for the first, prescribed implementation and, together with the residual control, to termination and expected sampling bounds for the second, adaptive implementation. Combining these results with dimension truncation and finite element estimates gives the total error bounds for the original PDE.

%%%%%%%%%%%%%%%%%%%%%%%%%%%%%%%%%%%%%%%%%%%%%%%%%%
\subsection{Lattice reconstruction error}\label{subsec:reconstruction}
We require the lattice construction to satisfy the covering condition~\eqref{eq:covering}. We first verify its success probability and bound the sample count in terms of $|\Ical|$ and $N_{\Ical}$. 

\begin{lemma}\label{lem:prob_bound_covering}
    Let $\Ical\subset\ZZ^s$ be finite and nonempty, and fix $c_{\mathrm{lat}}>1$ and $0<\delta<1$. Choose $n$ and $L$ as in \cref{subsec:first}. The covering condition $G$ in \eqref{eq:covering} satisfies $\PP(G)\ge 1-\delta$. Moreover, there exists a constant $C_{c_{\mathrm{lat}},\delta}>0$, depending only on $c_{\mathrm{lat}}$ and $\delta$, such that the multiple lattice construction with $B$ shifts uses at most $C_{c_{\mathrm{lat}},\delta}B(1+|\Ical|+N_{\Ical})\log (e|\Ical|)$ function evaluations after a collection $\bsz_1,\ldots,\bsz_L$ has been accepted.
\end{lemma}

\begin{proof}
    Write $T=|\Ical|$. If $T=1$, the construction takes $n=2$ and $L=1$. The covering condition then holds automatically, and at most $2B$ function evaluations are used. Thus, both assertions hold in this case.

    Suppose that $T\ge2$. For distinct frequencies $\bsk,\bsl\in\Ical$, put $\bsm=\bsk-\bsl$. Since $n>N_{\Ical}$, there is a coordinate $j_0\in \{1{:}s\}$ such that $0<|m_{j_0}|<n$. In particular, $m_{j_0}$ is invertible modulo the prime $n$. Hence, after the other $s-1$ components of $\bsz_t$ have been chosen, the congruence $\bsm\cdot\bsz_t\equiv0\pmod n$ uniquely determines its $j_0$-th component. Thus, there exist exactly $n^{s-1}$ solutions in $\{0,1,\ldots,n-1\}^s$, one of which is $\bszero$. Since $\bsz_t$ is chosen uniformly from the nonzero vectors,
    \[  \PP\left(\bsm\cdot\bsz_t\equiv0\pmod n\right) =\frac{n^{s-1}-1}{n^s-1} \le\frac{1}{n}. \]

    For a fixed $\bsk\in\Ical$, failure to belong to $\Ical_t$ means that it collides with at least one of the other $T-1$ frequencies. The union bound gives 
    \[ \PP(\bsk\notin\Ical_t) \le\frac{T-1}{n}<\frac{1}{c_{\mathrm{lat}}}. \]
    Since $\bsz_1,\ldots,\bsz_L$ are independent, the probability that $\bsk$ is not isolated in any of the $L$ lattices is at most $((T-1)/n)^L$. Applying the union bound over all $\bsk\in\Ical$, we get
    \[  \PP(G^c) \le T\left(\frac{T-1}{n}\right)^L \le Tc_{\mathrm{lat}}^{-L} \le\delta, \]
    where the last inequality follows from the choice of $L$.

    It remains to bound the sample count. Bertrand's postulate and the choice of the smallest admissible prime give $n\le C_{c_{\mathrm{lat}}}(1+T+N_{\Ical})$. Moreover,
    \[  L\le 1+\frac{\log T+\log(1/\delta)}{\log c_{\mathrm{lat}}}\le C_{c_{\mathrm{lat}},\delta}\log(eT). \]
    Once accepted, at most $BLn$ function evaluations are used, giving the stated bound.
\end{proof}

We next compare the reconstruction error with the exact Fourier truncation error. The first estimate averages only over the shifts for a fixed accepted collection, whereas the second estimate also averages over the collection.

\begin{theorem}\label{thm:comparison_reconstruction_truncation_errors}
    Let $f$ have an absolutely convergent Fourier series, and let $f_{\Ical}$ be its Fourier truncation to a nonempty finite index set $\Ical\subset \ZZ^s$. For every fixed collection $\bsZ=(\bsz_1,\ldots,\bsz_L)$ satisfying the condition $G$ in \eqref{eq:covering}, 
    \begin{align}\label{eq:comparison_reconstruction_truncation_errors1}
        \EE_{\bsDelta_1,\ldots,\bsDelta_B}\|f-A_{N,\Ical}^{\mathrm{mult},B}f\|_{L_2(U_s)}^2 \le \left(1+\frac{L}{B}\right) \| f-f_{\Ical}\|_{L_2(U_s)}^2.
    \end{align}
    Moreover, for the construction with $c_{\mathrm{lat}}=4$ and $\delta=1/2$,
    \begin{align}\label{eq:comparison_reconstruction_truncation_errors2}
        \EE_{\bsZ\mid G, \bsDelta_1,\ldots,\bsDelta_B}\|f-A_{N,\Ical}^{\mathrm{mult},B}f\|_{L_2(U_s)}^2 \le \left(1+\frac{1}{B}\right) \| f-f_{\Ical}\|_{L_2(U_s)}^2,
    \end{align}
    where the expectation is taken with respect to not only the $B$ shifts but also the accepted collection $\bsZ$. These bounds hold for $V_h$-valued functions satisfying $\sum_{\bsk\in \ZZ^s}\|\widehat{f}(\bsk)\|_V<\infty$, using $L_2(U_s;V)$.
\end{theorem}

\begin{proof}
    To prove \eqref{eq:comparison_reconstruction_truncation_errors1}, we follow the argument in \cite[Proof of Theorem~4.6]{CG26}, adapted to the present frequency assignment and the average over $B$ independent shifts. Fix an accepted collection $\bsZ$. For $\bsk\in\widetilde{\Ical}_t$, the character property gives
    \[ \widehat{f}_{N_1,\bsDelta,\Ical}^{\mathrm{mult}}(\bsk)-\widehat{f}(\bsk) = \sum_{\bsl\in P_{n,\bsz_t}^{\perp}\setminus\{\bszero\}}\widehat{f}(\bsk+\bsl)\, e^{2\pi\icomp\bsl\cdot\bsDelta}. \]
    Since $\bsk$ is isolated in its assigned lattice, every frequency $\bsk+\bsl$ in this sum lies outside $\Ical$. To count how often an omitted frequency contributes to the reconstructed coefficients, define, for $\bsl\notin\Ical$,
    \[  \mu_{\bsZ}(\bsl) = \sum_{t=1}^L \#\left\{\bsk\in\widetilde{\Ical}_t \mid (\bsl-\bsk)\cdot\bsz_t\equiv0\pmod n \right\}.  \]
    Each coefficient error has mean zero under a uniform shift. Thus, it follows from the orthonormality of the Fourier modes and independence of the $B$ shifts that
    \begin{align}\label{eq:alias_identity}
        \EE_{\bsDelta_1,\ldots,\bsDelta_B}\|f-A_{N,\Ical}^{\mathrm{mult},B}f\|_{L_2(U_s)}^2 = \sum_{\bsl\notin\Ical}\left(1+\frac{\mu_{\bsZ}(\bsl)}{B}\right)|\widehat{f}(\bsl)|^2.
    \end{align}
    For each lattice, at most one isolated target frequency has a given residue. Hence $\mu_{\bsZ}(\bsl)\le L$, proving the first bound \eqref{eq:comparison_reconstruction_truncation_errors1}.

    We now average over the accepted collections with $c_{\mathrm{lat}}=4$ and $\delta=1/2$. By \eqref{eq:alias_identity}, it suffices to show that $\EE_{\bsZ\mid G}[\mu_{\bsZ}(\bsl)]\le1$ for any $\bsl\notin\Ical$. Write $T=|\Ical|$. If $T=1$, then $L=1$ and this follows from the preceding bound. Suppose that $T\ge2$. 
    
    First, suppose that $\bsl\equiv\bsk_0\pmod n$ componentwise for some $\bsk_0\in\Ical$. Such a frequency $\bsk_0$ is unique because $n>N_{\Ical}$, and it collides with $\bsl$ in every lattice. Any other target frequency colliding with $\bsl$ also collides with $\bsk_0$, and hence cannot be isolated in that lattice. Since $\bsk_0$ is assigned to exactly one lattice on $G$, $\mu_{\bsZ}(\bsl)=1$.

    Otherwise, $\bsl-\bsk$ is nonzero modulo $n$ for every $\bsk\in\Ical$. Put $q_0=(T-1)/n$. We estimate assignment probabilities under the original independent draws, before imposing the covering condition $G$. For $\bsk$ to be assigned to the $t$-th lattice, it must fail to be isolated in every preceding lattice. As in the proof of \cref{lem:prob_bound_covering}, each such failure probability is bounded above by $q_0$, and the pairwise collision probability by $1/n$. Thus, independence of the generating vectors gives
    \begin{align*}
    & \PP\left( \bsk\in\widetilde{\Ical}_t,\, (\bsl-\bsk)\cdot\bsz_t\equiv0\pmod n
        \,\middle|\,G \right) \\
    & \quad \le \frac{\PP\left(\bsk\notin\Ical_r\text{ for all }r<t,\,(\bsl-\bsk)\cdot\bsz_t\equiv0\pmod n \right)}{\PP(G)}\le \frac{q_0^{t-1}}{n\PP(G)},
    \end{align*}
    where the first inequality follows by dropping the covering condition $G$ and the requirement $\bsk\in\Ical_t$ from the numerator. By \cref{lem:prob_bound_covering}, $\PP(G)\ge1/2$. Also, $n>4(T-1)$ and integrality of $n$ imply $n\ge4T-3$. Summing over $\bsk\in\Ical$ and $t=1,\ldots,L$ yields
    \begin{align*}
        \EE_{\bsZ\mid G}[\mu_{\bsZ}(\bsl)] \le \frac{T}{n\PP(G)}\sum_{t=1}^L q_0^{t-1} \le \frac{T}{\PP(G)(n-T+1)} \le \frac{2T}{3T-2} \le1,
    \end{align*}
    where $T\ge2$ is used in the last inequality. Taking the conditional expectation of \eqref{eq:alias_identity} proves \eqref{eq:comparison_reconstruction_truncation_errors2}.

    These bounds also hold for $V_h$-valued functions satisfying $\sum_{\bsk\in\ZZ^s}\|\widehat f(\bsk)\|_V<\infty$, with $L_2(U_s)$ replaced by $L_2(U_s;V)$.
\end{proof}

The factor $1+B^{-1}$ in \eqref{eq:comparison_reconstruction_truncation_errors2} is independent of the number of lattices $L$. This allows $B$ to remain fixed as the index set grows in the adaptive analysis. The estimate also applies when $\Ical$ is selected from earlier computations: conditioning on the past fixes $\Ical$, and fresh randomness for the lattice construction and shifts gives the corresponding conditional bound.

%%%%%%%%%%%%%%%%%%%%%%%%%%%%%%%%%%%%%%%%%%%%%%%%%%
\subsection{Error bounds for the prescribed implementation}
\label{subsec:parameterweights}

We now apply the reconstruction estimates to the prescribed weighted hyperbolic cross $\Ical=\Acal_{s,\alpha,\bsgamma}(M)$. Throughout this subsection, we set $B=1$, so that $N=Ln$. We first derive an error bound in terms of the sample count, and then use the parametric regularity of the PDE solution to choose the weights and obtain dimension-independent bounds.

Substituting the second bound in \eqref{eq:size_and_L2_error} into \eqref{eq:comparison_reconstruction_truncation_errors1} with $B=1$ gives $\mathrm{err}_2^{\mathrm{rand}}\le \sqrt{1+L}/M$. Thus, the present frequency assignment recovers the error bound in \cite[Theorem~4.6]{CG26}. Following \cite[Corollary~4.7]{CG26}, we express the error in terms of the sample count. Put $T=|\Ical|$ and let $N=Ln$ be the sample count associated with the chosen $M$. As observed in \cite[Section~4.3]{CG26}, the coordinate width satisfies $N_{\Ical}\le T-1$. The choice of $n$ and \cref{lem:prob_bound_covering} give $T\le N\le C_{c_{\mathrm{lat}},\delta}T\log(eT)$. For any $\lambda>1/\alpha$, the first bound in \eqref{eq:size_and_L2_error} and $T\le N$ imply $N\le C_{c_{\mathrm{lat}},\delta}M^\lambda S_{s,\alpha,\bsgamma}(\lambda)\log(eN)$. Combining this with $L+1\le C_{c_{\mathrm{lat}},\delta}\log(eN)$ yields
\begin{align}\label{eq:fixedrate}
    \mathrm{err}_2^{\mathrm{rand}}\left(A_{N,\Ical}^{\mathrm{mult},1}, H_{s,\alpha,\bsgamma}\right) \le C_{c_{\mathrm{lat}},\delta,\lambda} S_{s,\alpha,\bsgamma}(\lambda)^{1/\lambda} \frac{\log(eN)^{1/\lambda+1/2}}{N^{1/\lambda}}.
\end{align}
The constant $C_{c_{\mathrm{lat}},\delta,\lambda}$ is independent of $s,M,\alpha$, and $\bsgamma$. This estimate retains the logarithmic factor explicitly; for every $\xi>0$, that factor is bounded by $C_{\lambda,\xi}N^\xi$.

For $c_{\mathrm{lat}}=4$ and $\delta=1/2$, averaging over the accepted collection as well as the shift reduces the logarithmic exponent to $1/\lambda$. Indeed, \eqref{eq:comparison_reconstruction_truncation_errors2} with $B=1$ gives
\begin{align*}
    \sup_{\|f\|_{H_{s,\alpha,\bsgamma}}\le1}\left(\EE_{\bsZ\mid G,\bsDelta_1}\|f-A_{N,\Ical}^{\mathrm{mult},1}f\|_{L_2(U_s)}^2\right)^{1/2} \le C_\lambda S_{s,\alpha,\bsgamma}(\lambda)^{1/\lambda}\frac{\log(eN)^{1/\lambda}}{N^{1/\lambda}}.
\end{align*}

We next bound the norm of the finite element solution in the weighted Korobov space. Fix $\alpha\in\NN$ and, for $j\ge1$, put 
\[ b_j=\|\psi_j\|_{L_\infty(D)}/(\sqrt{6}\,a_{\min}).\]
We omit parameters with $b_j=0$. Let $S(\ell,m)$ denote a Stirling number of the second kind, with $S(0,0)=1$ and $S(\ell,0)=0$ for $\ell>0$. For $\fraku\subseteq\{1{:}s\}$, define
\begin{align}\label{eq:Du}
    D_{\fraku}=\sum_{\bsm_{\fraku}\in\{1{:}\alpha\}^{|\fraku|}}|\bsm_{\fraku}|!\prod_{j\in\fraku}b_j^{m_j}S(\alpha,m_j),  \qquad D_{\emptyset}=1,
\end{align}
where $|\bsm_{\fraku}|=\sum_{j\in\fraku}m_j$, and set
\begin{align}\label{eq:Cs}
    C_s(\lambda)=S_{s,\alpha,\bsgamma}(\lambda)^{2/\lambda}\sum_{\fraku\subseteq\{1{:}s\}}\frac{D_{\fraku}^2}{\gamma_{\fraku}^2}.
\end{align}
The following theorem separates the PDE data from the choice of weights.

\begin{theorem}\label{thm:parameter}
Under \cref{ass:A1,ass:A2}, let $\alpha\in\NN$ and $1/\alpha<\lambda<2$, and choose positive weights with $\gamma_{\emptyset}=1$. For a fixed accepted collection on $\Ical=\Acal_{s,\alpha,\bsgamma}(M)$, put $u^{\mathrm{pre}}_{s,h,N}
=A_{N,\Ical}^{\mathrm{mult},1}u_{s,h}$. Then
\begin{align}\label{eq:parametererror}
    \qquad \left(\EE_{\bsDelta_1}\|u_{s,h}-u^{\mathrm{pre}}_{s,h,N}\|_{L_2(D\times U_s)}^2\right)^{1/2} \le C_{c_{\mathrm{lat}},\delta,\lambda}\frac{c_D\|q\|_{V^*}}{a_{\min}}C_s(\lambda)^{1/2}\frac{\log(eN)^{1/\lambda+1/2}}{N^{1/\lambda}}.
\end{align}
The constant $C_{c_{\mathrm{lat}},\delta,\lambda}$ is independent of $s,h,N,q$, $\alpha$, and the weights.
\end{theorem}

\begin{proof}
For fixed $s$ and $h$, the finite element matrix is smooth, periodic, and uniformly positive definite in $\bsy$. Consequently, $u_{s,h}$ is a smooth periodic $V_h$-valued function. The parametric regularity estimate in \cite[Theorem~2.3]{KKS20}, which includes the finite element solution, gives
\begin{align}\label{eq:periodicderivative}
     \|\partial_{\bsy}^{\boldsymbol{\nu}}u_{s,h}(\cdot,\bsy)\|_V\le\frac{\|q\|_{V^*}}{a_{\min}}(2\pi)^{|\boldsymbol{\nu}|}\sum_{\bsm\le\boldsymbol{\nu}}|\bsm|!\prod_{j=1}^s b_j^{m_j}S(\nu_j,m_j),\qquad \boldsymbol{\nu}\in\NN_0^s,
\end{align}
where $\NN_0=\NN\cup\{0\}$ and inequalities between multi-indices are componentwise. In particular, with $\partial_{\fraku}^{\alpha}=\prod_{j\in\fraku}\partial_{y_j}^{\alpha}$, this bounds $\|\partial_{\fraku}^{\alpha}u_{s,h}\|_V$ by $(\|q\|_{V^*}/a_{\min})(2\pi)^{\alpha|\fraku|}D_{\fraku}$.

The mixed derivative representation in \cref{subsec:korobov} also holds for $V_h$-valued functions by Parseval's identity. Cauchy--Schwarz in the inactive variables yields
\begin{align}\label{eq:weightedregularity}
    \sum_{\bsk\in\ZZ^s}r_{\alpha,\bsgamma}(\bsk)^2\|\widehat{u}_{s,h}(\cdot,\bsk)\|_V^2 & \le \sum_{\fraku\subseteq\{1{:}s\}}\frac{\displaystyle\int_{U_s}\|\partial_{\fraku}^{\alpha}u_{s,h}(\cdot,\bsy)\|_V^2\rd\bsy}{(2\pi)^{2\alpha|\fraku|}\gamma_{\fraku}^2}\\
    & \le\left(\frac{\|q\|_{V^*}}{a_{\min}}\right)^2\sum_{\fraku\subseteq\{1{:}s\}}\frac{D_{\fraku}^2}{\gamma_{\fraku}^2}.
\end{align}
The Poincar\'{e} inequality gives
\begin{align}\label{eq:physicalregularity}
    \|u_{s,h}\|_{L_2(D;H_{s,\alpha,\bsgamma})}^2 \le\left(\frac{c_D\|q\|_{V^*}}{a_{\min}}\right)^2 \sum_{\fraku\subseteq\{1{:}s\}}\frac{D_{\fraku}^2}{\gamma_{\fraku}^2}.
\end{align}
Applying \eqref{eq:fixedrate} for almost every $\bsx\in D$ and integrating over $D$ proves \eqref{eq:parametererror}.
\end{proof}

We now choose weights for which $C_s(\lambda)$ remains bounded as $s$ increases. A useful way to balance the two factors in \eqref{eq:Cs} is to majorize $D_{\fraku}$ by $F_{\fraku}>0$, with $F_{\emptyset}=1$, and choose $\gamma_{\fraku}=(F_{\fraku}^2/[2\zeta(\alpha\lambda)]^{|\fraku|})^{1/(2+\lambda)}$. Direct substitution then gives
\begin{align}\label{eq:weightbalance}
    C_s(\lambda)^{\lambda/(2+\lambda)}\le\sum_{\fraku\subseteq\{1{:}s\}}[2\zeta(\alpha\lambda)]^{2|\fraku|/(2+\lambda)}F_{\fraku}^{2\lambda/(2+\lambda)}.
\end{align}
We use this observation for the POD and product choices.

\subsubsection{POD weights}
To separate the order $|\fraku|$ from the individual variables, put $\operatorname{Bell}_{\alpha}(x)=\sum_{m=1}^{\alpha}S(\alpha,m)x^m$. The bound $|\bsm_{\fraku}|\le\alpha|\fraku|$ implies
\begin{align}\label{eq:Bellbound}
    D_{\fraku}\le(\alpha|\fraku|)!\prod_{j\in\fraku}\operatorname{Bell}_{\alpha}(b_j).
\end{align}
The following POD weights give dimension-independent bounds.

\begin{theorem}\label{thm:POD}
Assume the conditions of \cref{thm:parameter} and the existence of $\lambda\in (1/\alpha,2/(2\alpha-1))$ such that $\sum_{j\ge1}b_j^{2\lambda/(2+\lambda)}<\infty$. The POD weights
\begin{align}\label{eq:POD}
    \gamma_{\fraku} = \left(\frac{[(\alpha|\fraku|)!]^2}{[2\zeta(\alpha\lambda)]^{|\fraku|}}\prod_{j\in\fraku}\operatorname{Bell}_{\alpha}(b_j)^2\right)^{1/(2+\lambda)}
\end{align}
satisfy $\sup_{s\ge1}C_s(\lambda)<\infty$. If \cref{ass:A3} holds with $p\in\bigcup_{k\ge1}(2/(2k+1),1/k)$, one may take $\alpha=\lfloor1/p\rfloor$ and $\lambda=2p/(2-p)$ to obtain
\begin{align}\label{eq:weightrate}
    \left(\EE_{\bsDelta_1}\|u_{s,h}-u^{\mathrm{pre}}_{s,h,N}\|_{L_2(D\times U_s)}^2\right)^{1/2}\le C\frac{c_D\|q\|_{V^*}}{a_{\min}}\cdot\frac{\log(eN)^{1/p}}{N^{1/p-1/2}},
\end{align}
where $C$ is independent of $s,h,N$, and $q$.
\end{theorem}

\begin{proof}
Since $b_j \to 0$ and $\operatorname{Bell}_{\alpha}(b_j)\le \operatorname{Bell}_{\alpha}(1)b_j$ whenever $b_j\le1$, the sum $H_{\alpha,\lambda}=\sum_{j\ge1}\operatorname{Bell}_{\alpha}(b_j)^{2\lambda/(2+\lambda)}$ is finite. Substituting the POD majorant \eqref{eq:Bellbound} into the balancing estimate and grouping subsets by their cardinality gives
\[
 C_s(\lambda)^{\lambda/(2+\lambda)}
 \le\sum_{k=0}^{\infty}
       \frac{[(\alpha k)!]^{2\lambda/(2+\lambda)}}{k!}
       \left([2\zeta(\alpha\lambda)]^{2/(2+\lambda)} H_{\alpha,\lambda}\right)^k,
\]
where the factor $1/k!$ comes from expanding $H_{\alpha,\lambda}^k$. The series converges by the ratio test because $2\alpha\lambda/(2+\lambda)<1$. For $\lambda=2p/(2-p)$, the restrictions become $1/p-1/2<\alpha<1/p$; the stated range of $p$ makes $\alpha=\lfloor1/p\rfloor$ admissible. Substitution into the parameter error bound gives the stated rate.
\end{proof}

\subsubsection{SPOD weights}
The factorial in \eqref{eq:Bellbound} loses the dependence on the individual derivative orders. Keeping those orders in the weights removes the additional restriction $2\alpha \lambda/(2+\lambda)<1$, as we now show.

\begin{theorem}\label{thm:uniformCs}
Assume the conditions of \cref{thm:parameter} and the existence of $\lambda>1/\alpha$ such that $\sum_{j\ge1}b_j^{2\lambda/(2+\lambda)}<\infty$. The SPOD weights
\begin{align}\label{eq:SPOD}
    \gamma_{\fraku}  = \sum_{\bsm_{\fraku}\in\{1{:}\alpha\}^{|\fraku|}}(|\bsm_{\fraku}|!)^{2/(2+\lambda)}\prod_{j\in\fraku}\left(\frac{b_j^{m_j}S(\alpha,m_j)}{\sqrt{2\zeta(\alpha\lambda)}}\right)^{2/(2+\lambda)}
\end{align}
satisfy $\sup_{s\ge1}C_s(\lambda)<\infty$. In particular, under \cref{ass:A3}, the choices
\begin{align}\label{eq:pchoice}
 \lambda=\frac{2p}{2-p},\qquad
 \alpha=\left\lfloor\frac1p+\frac12\right\rfloor
\end{align}
are admissible for every $0<p<1$ and give \eqref{eq:weightrate}.
\end{theorem}

\begin{proof}
Since $0<2/(2+\lambda)<1$, subadditivity gives $D_{\fraku}^2/\gamma_{\fraku}^2\le \gamma_{\fraku}^{\lambda}[2\zeta(\alpha\lambda)]^{|\fraku|}$. Thus $C_s(\lambda)^{\lambda/(2+\lambda)}\le S_{s,\alpha,\bsgamma}(\lambda)$. The SPOD weight $\gamma_\fraku$ consists of $\alpha^{|\fraku|}$ terms. Since the inequality $(\sum_{i=1}^{m}a_i)^\lambda \le m^{\max\{\lambda-1,0\}}\sum_{i=1}^{m}a_i^\lambda$ holds for any non-negative $a_1,\ldots,a_m$ and $\lambda>0$, we obtain
\begin{align*}
    S_{s,\alpha,\bsgamma}(\lambda) & \le \sum_{\fraku\subseteq\{1{:}s\}} [2\zeta(\alpha\lambda)]^{2|\fraku|/(2+\lambda)}\alpha^{|\fraku|\max\{\lambda-1,0\}} \\
    & \qquad \times \sum_{\bsm_{\fraku}\in\{1{:}\alpha\}^{|\fraku|}}(|\bsm_{\fraku}|!)^{2\lambda/(2+\lambda)}\prod_{j\in\fraku}[b_j^{m_j}S(\alpha,m_j)]^{2\lambda/(2+\lambda)}.
\end{align*}
Extend $\bsm_{\fraku}$ by zero and group terms by the total derivative order $k=|\bsm|$. For $0\le m_j\le\alpha$, we have
$\prod_jm_j!\le\alpha^k$, so the multinomial theorem yields
\[
 \sum_{\substack{\bsm\in\{0,\ldots,\alpha\}^s\\|\bsm|=k}}
                  \prod_jb_j^{2\lambda m_j/(2+\lambda)}
 \le\frac{\alpha^k}{k!}
          \left(\sum_{j=1}^s b_j^{2\lambda/(2+\lambda)}\right)^k.
\]
Using $|\fraku|\le k$ for the remaining factors, we obtain
\begin{align}\label{eq:Csuniform}
    C_s(\lambda)^{\lambda/(2+\lambda)} \le \sum_{k=0}^{\infty}\frac{B_{\alpha,\lambda}^k}{(k!)^{1-2\lambda/(2+\lambda)}},
\end{align}
with 
\[  B_{\alpha,\lambda} = \alpha^{\max\{1,\lambda\}}[2\zeta(\alpha\lambda)]^{2/(2+\lambda)}\left[\max_{1\le m\le\alpha}S(\alpha,m)\right]^{2\lambda/(2+\lambda)}\sum_{j\ge1}b_j^{2\lambda/(2+\lambda)}.
\]
This series converges for every finite $B_{\alpha,\lambda}$, since $2\lambda/(2+\lambda)<1$. Finally, \eqref{eq:pchoice} gives $2\lambda/(2+\lambda)=p$ and $\alpha>1/\lambda$, so \cref{thm:parameter} proves \eqref{eq:weightrate}.
\end{proof}

With the SPOD weights and parameters above, set $c_{\mathrm{lat}}=4$ and $\delta=1/2$. Averaging over the accepted
lattice collection as well as the shift gives a stronger SPOD estimate.
Indeed, combining \eqref{eq:comparison_reconstruction_truncation_errors2}
with the same regularity argument gives
\[
    \left(\EE_{\bsZ\mid G,\bsDelta_1}
    \|u_{s,h}-u^{\mathrm{pre}}_{s,h,N}\|_{L_2(D\times U_s)}^2
    \right)^{1/2}
    \le C\frac{c_D\|q\|_{V^*}}{a_{\min}}
    \frac{\log(eN)^{1/p-1/2}}{N^{1/p-1/2}},
\]
where $C$ is independent of $s,h,N$, and $q$.
The fixed-collection estimate \eqref{eq:weightrate} applies without
averaging over the construction.

\subsubsection{Product weights}
Product weights simplify the dependence on subsets but require a stronger summability condition for the bound below. If $\fraku=\{j_1<\cdots<j_k\}$, then $j_i\ge i$ and $(\alpha k)!\le\prod_{i=1}^k(\alpha i)^\alpha$. Consequently,
\begin{align}\label{eq:productD}
    D_{\fraku}\le\prod_{j\in\fraku}(\alpha j)^\alpha\operatorname{Bell}_{\alpha}(b_j).
\end{align}
We apply \eqref{eq:weightbalance} to this product majorant.

\begin{theorem}\label{thm:product}
Assume the conditions of \cref{thm:parameter} and the existence of $\lambda>1/\alpha$ such that $\sum_{j\ge1}(j^\alpha b_j)^{2\lambda/(2+\lambda)}<\infty$. The product weights
\begin{align}\label{eq:productweights}
    \gamma_{\fraku} = \prod_{j\in\fraku}\left(\frac{[(\alpha j)^\alpha\operatorname{Bell}_{\alpha}(b_j)]^2}{2\zeta(\alpha\lambda)}\right)^{1/(2+\lambda)}
\end{align}
satisfy $\sup_{s\ge1}C_s(\lambda)<\infty$. If \cref{ass:A3,ass:A5} hold with $0<p<1/2$, an integer $1\le\alpha<1/p-1$ and
\begin{align}\label{eq:productlambda}
 \max\left\{\frac1\alpha,
            \frac1{1/p-\alpha-1/2}\right\}<\lambda<2
\end{align}
satisfy the summability condition. For every $0<\xi<\min\{\alpha,1/p-\alpha-1/2\}$, $\lambda$ can be chosen so that the error in \eqref{eq:parametererror} is bounded by
\[  C_\xi\frac{c_D\|q\|_{V^*}}{a_{\min}}\,N^{-\min\{\alpha,1/p-\alpha-1/2\}+\xi},  \]
with $C_\xi$ independent of $s,h,N$, and $q$. An integer maximizing this exponent is
\begin{align}\label{eq:productalpha}
    \alpha=\left\lfloor\frac1{2p}+\frac14\right\rfloor.
\end{align}
\end{theorem}

\begin{proof}
The balancing estimate, the expansion over subsets, and $1+x\le e^x$
give
\begin{align*}
 C_s(\lambda)^{\lambda/(2+\lambda)} \le\exp\left([2\zeta(\alpha\lambda)]^{2/(2+\lambda)}\sum_{j\ge1}[(\alpha j)^\alpha\operatorname{Bell}_{\alpha}(b_j)]^{2\lambda/(2+\lambda)}
 \right).
\end{align*}
The exponent is finite because $\operatorname{Bell}_{\alpha}(b_j)\le C_\alpha b_j$
for all sufficiently large $j$. Under \cref{ass:A3,ass:A5}, monotonicity gives $jb_j^p\le\sum_{\ell\ge1}b_\ell^p$, and therefore
\[
 \sum_{j\ge1}(j^\alpha b_j)^{2\lambda/(2+\lambda)}
 \le\left(\sum_{\ell\ge1}b_\ell^p\right)^{2\lambda/(p(2+\lambda))}
     \sum_{j\ge1}j^{-(1/p-\alpha)2\lambda/(2+\lambda)}<\infty
\]
when \eqref{eq:productlambda} holds. Choose $1/\lambda$ within $\xi/2$ of $\min\{\alpha,1/p-\alpha-1/2\}$ from below and absorb the logarithmic factor into $N^{\xi/2}$. The maximizing integer in \eqref{eq:productalpha} is obtained by rounding $1/(2p)-1/4$ to the nearest integer.
\end{proof}

Before turning to the residual-based adaptive analysis, we record a consequence of the same regularity estimates for the Fourier coefficients. For $0<p<1$, choose $\alpha$ and $\lambda$ as in \eqref{eq:pchoice}. H\"older's inequality and \eqref{eq:weightedregularity} give
\begin{align}\label{eq:bridge}
    U_{p,s,h} & \coloneqq \left(\sum_{\bsk\in\ZZ^s}\|\widehat u_{s,h}(\cdot,\bsk)\|_V^p\right)^{1/p} \notag\\
    & \: \le \left(\sum_{\bsk\in\ZZ^s}r_{\alpha,\bsgamma}(\bsk)^2\|\widehat u_{s,h}(\cdot,\bsk)\|_V^2\right)^{1/2}S_{s,\alpha,\bsgamma}(\lambda)^{1/\lambda} \le \frac{\|q\|_{V^*}}{a_{\min}}C_s(\lambda)^{1/2}.
\end{align}
With the SPOD choice in \cref{thm:uniformCs}, the right-hand side
is bounded independently of $s$ and $h$.
These weights are used only to prove the coefficient bound;
the adaptive implementation does not take them as input.

%%%%%%%%%%%%%%%%%%%%%%%%%%%%%%%%%%%%%%%%%%%%%%%%%%
\subsection{Residual control and marked Fourier truncation}
\label{subsec:residualanalysis}

We now turn to the adaptive implementation. Its stopping rule requires a computable bound on the error, while its marking rule must control the exact Fourier truncation error on the enlarged set. The subsequent results establish these properties using only the ellipticity bounds.

We first relate the residual indicator to the error for the finite element problem.
\begin{proposition}\label{prop:residual}
Suppose that \cref{ass:A1,ass:A2} hold. Let $v_h$ be a $V_h$-valued trigonometric polynomial supported on a finite set $\Ical$ containing $\bszero$. Then the indicator \eqref{eq:eta} satisfies
\begin{align}
 \|u_{s,h}-v_h\|_{L_2(U_s;V)} & \le \eta(v_h) \le \frac{a_{\max}}{a_{\min}} \|u_{s,h}-v_h\|_{L_2(U_s;V)}, \label{eq:energycertificate}\\
 \|u_{s,h}-v_h\|_{L_2(D\times U_s)} & \le c_D\eta(v_h). \label{eq:spatialcertificate}
\end{align}
\end{proposition}

\begin{proof}
Put $e_h(\cdot,\bsy)=u_{s,h}(\cdot,\bsy)-v_h(\cdot,\bsy)$. The finite element weak formulation of \eqref{eq:PDE_model} gives
\[
 \langle\Rcal(v_h;\bsy),w_h\rangle_{V_h^*,V_h}
 =\int_D a_s(\bsx,\bsy)\nabla e_h(\bsx,\bsy)
       \cdot\overline{\nabla w_h(\bsx)}\rd\bsx.
\]
Boundedness and coercivity, with $w_h=e_h(\cdot,\bsy)$ for the
lower bound, imply
\[
 a_{\min}\|e_h(\cdot,\bsy)\|_V
 \le\|\Rcal(v_h;\bsy)\|_{V_h^*}
 \le a_{\max}\|e_h(\cdot,\bsy)\|_V.
\]
Recall that the Fourier coefficients of the residual vanish outside $\Ncal(\Ical)$, as discussed in \cref{subsubsec:residual}. Squaring and integrating over $U_s$, and applying Parseval's identity to the residual, gives
\[
 \int_{U_s}\|\Rcal(v_h;\bsy)\|_{V_h^*}^2\rd\bsy
 =\sum_{\bsk\in\Ncal(\Ical)}\|R_{\bsk}(v_h)\|_{V_h^*}^2
 =a_{\min}^2\eta(v_h)^2.
\]
This proves \eqref{eq:energycertificate}.
The Poincar\'e inequality gives \eqref{eq:spatialcertificate}.
\end{proof}

We next show that residual marking controls the exact Fourier truncation error on the enlarged set. This comparison is the link between the residual and the reconstruction estimate of \cref{thm:comparison_reconstruction_truncation_errors}.

\begin{lemma}\label{lem:projection}
Under the assumptions of \cref{prop:residual}, let
$0<\tau<a_{\min}/a_{\max}$ and
$\Ical\subseteq\Jcal\subseteq\Ncal(\Ical)$ satisfy \eqref{eq:mark}.
Then
\begin{align}\label{eq:projection}
    \|u_{s,h}-u_{s,h,\Jcal}\|_{L_2(U_s;V)} \le\kappa_\tau \|u_{s,h}-v_h\|_{L_2(U_s;V)},
\end{align}
with $\kappa_\tau =(a_{\max}-a_{\min}+2a_{\max}\tau)/(a_{\min}+a_{\max})<1.$ The choice of $\tau$ in \cref{subsubsec:marking} gives
$\kappa_\tau=\kappa$.
\end{lemma}

\begin{proof}
Put $e_h(\cdot,\bsy)=u_{s,h}(\cdot,\bsy)-v_h(\cdot,\bsy)$. For each $\bsy$, define $\mathcal B(\bsy):V_h\to V_h$ by
\[  \langle\mathcal B(\bsy)v,w\rangle_V =\int_D a_s(\bsx,\bsy)\nabla v(\bsx)\cdot\overline{\nabla w(\bsx)}\rd\bsx.  \]
This operator is self-adjoint in the $V$ inner product, with eigenvalues in $[a_{\min},a_{\max}]$. Let $\vartheta=2/(a_{\min}+a_{\max})$ and
\[  z_h(\bsy)=\sum_{\bsk\in\Ncal(\Ical)}z_{\bsk}e^{2\pi\icomp\bsk\cdot\bsy},
\]
where $z_{\bsk}$ is defined by \eqref{eq:Riesz}. Then $z_h(\bsy)=\mathcal B(\bsy)e_h(\bsy)$, and the spectral bounds give
\[  \|e_h-\vartheta z_h\|_{L_2(U_s;V)} \le\frac{a_{\max}-a_{\min}}{a_{\min}+a_{\max}}\|e_h\|_{L_2(U_s;V)}.  \]
Write $z_{h,\Jcal}$ for the Fourier truncation of $z_h$ to $\Jcal$. The marking condition and \cref{prop:residual} imply
\[
 \|z_h-z_{h,\Jcal}\|_{L_2(U_s;V)}
 \le\tau\|z_h\|_{L_2(U_s;V)}
 \le\tau a_{\max}\|e_h\|_{L_2(U_s;V)}.
\]
Since $v_h+\vartheta z_{h,\Jcal}$ is supported on $\Jcal$, the best approximation property of Fourier truncation gives
\begin{align*}
    \|u_{s,h}-u_{s,h,\Jcal}\|_{L_2(U_s;V)} & \le \|e_h-\vartheta z_{h,\Jcal}\|_{L_2(U_s;V)}\\
    & \le \|e_h-\vartheta z_h\|_{L_2(U_s;V)} + \vartheta\|z_h-z_{h,\Jcal}\|_{L_2(U_s;V)}.
\end{align*}
The preceding two estimates prove \eqref{eq:projection}.
\end{proof}

\begin{remark}[Direct residual updates]\label{rem:Richardson}
    The proof also gives a computable alternative to the coefficient reconstruction:
    \[  v_h^{\mathrm{dir}} = v_h+\frac{2}{a_{\min}+a_{\max}}z_{h,\Jcal},  \]  
    which satisfies $\|u_{s,h}-v_h^{\mathrm{dir}}\|_{L_2(U_s;V)}\le\kappa_\tau\|u_{s,h}-v_h\|_{L_2(U_s;V)}$. This direct residual update uses reference stiffness solves, but no additional parameter-dependent PDE solves. For the chosen marking parameter, $\kappa_\tau=\kappa<1$, so repeated updates contract deterministically with the marking condition enforced at each step. For a fixed marked set $\Jcal$, the multiple lattice reconstruction has a different property: by \eqref{eq:comparison_reconstruction_truncation_errors2}, its mean-square error is bounded by $(1+B^{-1})$ times the squared Fourier truncation error on $\Jcal$, independently of the error in the current coefficients. It reconstructs all coefficients on $\Jcal$ from sampled finite element solutions, while the direct update modifies the coefficients on $\Ical$ and computes those on $\Jcal\setminus\Ical$ through one Richardson step. Both updates can use the same residual marking rule for adaptive enrichment. 
    
    In the present model \eqref{eq:PDE_model}--\eqref{eq:field_model}, the finite Fourier support of $a_s$ makes the residual of $v_h$ finitely supported, and its coefficients can be computed using the known finite element operators without sampling the solution map. A detailed analysis of the adaptive method based on these direct updates, including its total computational cost, is left for future work.
\end{remark}

%%%%%%%%%%%%%%%%%%%%%%%%%%%%%%%%%%%%%%%%%%%%%%%%%%
\subsection{Certified approximation and expected sample count}
\label{subsec:costproof}

We now combine residual marking with the conditional reconstruction estimate to prove termination and bound the sampling cost. The stabilization, restart, and deletion steps in \cref{alg:adaptive} control both the intermediate approximations and the final output. This is needed because the cost includes samples used in unsuccessful attempts. The analysis assumes exact finite element assembly and solves, and exact evaluation of the residual and coefficient norms.

\begin{theorem}\label{thm:main}
Under \cref{ass:A1,ass:A2,ass:A3}, fix $s$ and $V_h$, and put
$\lambda=2p/(2-p)$. Let $U_{p,s,h}$ be defined by
\eqref{eq:bridge}. For every $\varepsilon>0$, \cref{alg:adaptive}
terminates almost surely and returns $\Ecal$ satisfying
\begin{align}\label{eq:mainerror}
    \|u_{s,h}-u_{s,h,\varepsilon}^{\mathrm{ad}}\|_{L_2(D\times U_s)}
    \le\Ecal\le\varepsilon.
\end{align}
Let $N_\varepsilon$ be the total sample count, including repeated points
and samples used in unsuccessful attempts. Then
\begin{align}\label{eq:maincost}
    \EE N_\varepsilon
    \le C\left[1+
    \left(\frac{c_DU_{p,s,h}}{\varepsilon}\right)^\lambda\right]
    \log\left(2+\frac{c_DU_{p,s,h}}{\varepsilon}\right).
\end{align}
The constant $C$ depends on $p$, $a_{\min}$, $a_{\max}$, and
$\|a_0\|_{L_\infty(D)}^p+\sum_{j\ge1}\|\psi_j\|_{L_\infty(D)}^p$,
but is independent of $s,h,q$, and $\varepsilon$.
\end{theorem}

The quantity $U_{p,s,h}$ and the exponent $p$ enter only the analysis;
neither is an input to the algorithm. To express this bound in terms of
the PDE data, choose $\alpha$ as in \eqref{eq:pchoice}. For any positive
weights $\bsgamma$ with $\gamma_{\emptyset}=1$, \eqref{eq:bridge} gives
\begin{align}\label{eq:Lambda}
    c_DU_{p,s,h}\le\Lambda_s(\lambda)
    \coloneqq\frac{c_D\|q\|_{V^*}}{a_{\min}}\,C_s(\lambda)^{1/2}.
\end{align}
Thus \eqref{eq:maincost} also holds with $c_DU_{p,s,h}$ replaced by
$\Lambda_s(\lambda)$, with the same constant $C$. With the SPOD weights
in \eqref{eq:SPOD}, this upper bound is uniform in $s$ and $h$.
Since $\lambda=(1/p-1/2)^{-1}$, the leading tolerance exponent agrees
with that of the prescribed SPOD implementation. The sample count
excludes residual evaluation and reference stiffness solves; it is not a
bound on the total computational work. The constant may grow with the
ellipticity ratio, as do $B$ and $K$.

\begin{proof}[Proof of \cref{thm:main}]
Write $U_p=U_{p,s,h}$, which is bounded above as in \eqref{eq:bridge}, and $\chi=a_{\max}/a_{\min}$. Throughout this proof, an unqualified norm denotes $\|\cdot\|_{L_2(U_s;V)}$. Since $p<1$, the Fourier series is absolutely convergent in $V_h$, as required by \cref{thm:comparison_reconstruction_truncation_errors}. By \cref{lem:prob_bound_covering}, each accepted lattice collection is also obtained after finitely many draws almost surely. If $E_0\le\varepsilon_v$, the initial check returns zero with a valid certificate and uses no samples. We therefore assume $E_0>\varepsilon_v$.

\emph{Termination and certification.}
Consider an attempt at a stage whose incoming approximation has error at most $E$. The closed ball used in \eqref{eq:stabilize} contains $u_{s,h}$. Projection onto this ball cannot increase the error, and every stable approximation has error at most $2E$. Its support remains in the new set because that set contains the support of the stage input.

We show that each attempt succeeds within $K$ updates with conditional probability at least $1/2$. Consider one attempt, starting from $v_h^{(0)}=v_{h,j-1}$ with $\|u_{s,h}-v_h^{(0)}\|\le E$. Let $\Fcal_0$ denote the information available at its start, including all preceding computations. For $m=0,\ldots,K$, let $v_h^{(m)}$ be the approximation after $m$ updates, and let $\Fcal_m$ additionally include the random choices and computations made through those updates. If an approximation is accepted earlier, we keep $v_h^{(m)}$ equal to that approximation for the remaining values of $m$, only to make the notation well-defined.

Define
\[  F_m = \left\{ \eta(v_h^{(r)})>E/8\quad \text{for every $r=0,\ldots,m$} \right\}. \]
Thus, $F_m$ is the event that the attempt remains unaccepted after $m$ updates, and $F_K$ is the event that it fails and must be restarted. On $F_m$, the current approximation and its marked index set $\Jcal$ are determined by $\Fcal_m$. The next reconstruction uses fresh randomness, so \eqref{eq:comparison_reconstruction_truncation_errors2} applies to this set conditionally on $\Fcal_m$. Together with \cref{lem:projection} and the stabilization, this gives, for $0\le m<K$,
\begin{align}\label{eq:conditionalcontraction}
    \qquad \EE\left[ \|u_{s,h}-v_h^{(m+1)}\|^2 \,\middle|\,\Fcal_m \right] \le (1+B^{-1})\|u_{s,h}-u_{s,h,\Jcal}\|^2 \le \rho\|u_{s,h}-v_h^{(m)}\|^2,
\end{align}
on $F_m$, where $\rho<1$ is defined in \eqref{eq:adaptive_parameters}.

To account for early acceptance, put
\[  X_m=\bsone_{F_m}\|u_{s,h}-v_h^{(m)}\|^2. \]
Since $F_{m+1}\subseteq F_m$, \eqref{eq:conditionalcontraction} implies $\EE[X_{m+1}\mid\Fcal_m]\le\rho X_m$. The tower property of conditional expectation leads to
\[  \EE[X_m\mid\Fcal_0] \le \rho\,\EE[X_{m-1}\mid\Fcal_0] \le \cdots \le \rho^m X_0 \le \rho^m E^2. \]

On the failure event $F_K$, we have $\eta(v_h^{(K)})>E/8$. The upper bound in \eqref{eq:energycertificate} then yields $\|u_{s,h}-v_h^{(K)}\|>E/(8\chi)$. Consequently,
\[  \frac{E^2}{64\chi^2}\, \PP(F_K\mid\Fcal_0) \le \EE[X_K\mid\Fcal_0] \le \rho^K E^2,  \]
and hence
\[  \PP(F_K\mid\Fcal_0) \le64\chi^2\rho^K \le \frac{1}{2}
\]
by the choice of $K$ in \eqref{eq:restart_limit}.

The same bound holds after every restart, conditional on all preceding computations, including the failed attempts. Let $A$ be the number of attempts needed from the current attempt onward, including the current one. Repeated conditioning gives $\PP(A>r\mid\Fcal_0)\le 2^{-r}$ for $r=0,1,\ldots$, so that we have
\[  \EE[A\mid\Fcal_0] = \sum_{r=0}^{\infty}\PP(A>r\mid\Fcal_0) \le 2,
\]
and the number of attempts is finite almost surely.

On acceptance, $\|u_{s,h}-v_h^*\|\le E_j/4$. Deletion adds at most $E_j/2$, so the error of $v_{h,j}$ is at most $3E_j/4$. The recorded bound \eqref{eq:recorded_bound} is therefore valid and supplies the input bound for the next stage. Since only finitely many stages are needed to reach $E_j\le\varepsilon_v$, this proves almost sure termination and \eqref{eq:mainerror}.

\emph{Retained and intermediate index sets.}
We next bound the size of every set used in a reconstruction. For a sequence of blocks $(d_{\bsk})$ in a Hilbert space $X$, retaining the $m$ largest block norms gives
\begin{align}\label{eq:Stechkin}
    \left(\sum_{\text{omitted }\bsk}\|d_{\bsk}\|_X^2\right)^{1/2} \le C_p \left(\sum_{\bsk}\|d_{\bsk}\|_X^p\right)^{1/p} m^{-1/\lambda}, \qquad m\ge1.
\end{align}
Indeed, the $j$-th largest norm is at most $j^{-1/p}(\sum_{\bsk}\|d_{\bsk}\|_X^p)^{1/p}$, and summing its squared tail gives the result because $1/\lambda=1/p-1/2$.

Apply this estimate to the exact Fourier coefficients of $u_{s,h}$. There is a set, including $\bszero$, of size at most $C[1+(U_p/E_j)^\lambda]$ for which the Fourier truncation error is at most $E_j/4$. Since the accepted $v_h^*$ also has error at most $E_j/4$, deleting its coefficients outside that set incurs error at most $E_j/2$. Intersecting the set with the current support does not change this deletion. The minimality in \eqref{eq:deletion} gives
\begin{align}\label{eq:coarsesize}
    |\Ical_j|\le C[1+(U_p/E_j)^\lambda].
\end{align}
The exact coefficients are used only in this comparison argument.

Now consider an unaccepted approximation with support $\Ical$ of size $T$ at a stage with incoming bound $E$. Put $e=u_{s,h}-v_h$. Outside $\Ical$, its Fourier coefficients equal those of $u_{s,h}$; inside $\Ical$, H\"older's inequality and $\|e\|\le2E$ give
\begin{align}\label{eq:elp}
    \sum_{\bsk\in\ZZ^s}\|\widehat e(\cdot,\bsk)\|_V^p
    \le U_p^p+T^{1-p/2}(2E)^p.
\end{align}
The residual is the finite element operator applied to $e$. The finite Fourier expansion \eqref{eq:coefficient_fourier}, together with $(x+y)^p\le x^p+y^p$, therefore yields
\begin{align}\label{eq:Rlp}
    \sum_{\bsk\in\ZZ^s}\|R_{\bsk}(v_h)\|_{V_h^*}^p
    \le C_{a,p}\,[U_p^p+T^{1-p/2}(2E)^p],
\end{align}
where the constant $C_{a,p}=\|a_0\|_{L_\infty(D)}^p+2^{1-p}6^{-p/2}\sum_{j=1}^s\|\psi_j\|_{L_\infty(D)}^p$ is bounded independently of $s$. Because the approximation is unaccepted, the residual has $\ell_2(V_h^*)$ norm greater than $a_{\min}E/8$. Applying \eqref{eq:Stechkin} to its coefficients shows that the marking condition is met after adding at most $C[1+T+(U_p/E)^\lambda]$ indices. Indeed, the exponent of $T$ is one because $(1-p/2)\lambda/p=1$. There are at most $K$ updates per attempt, and every attempt starts from the set bounded in \eqref{eq:coarsesize}; the initial set $\Ical_0=\{\bszero\}$ satisfies the same bound directly. Thus every intermediate support at stage $j$ satisfies
\begin{align}\label{eq:allsize}
    T\le C[1+(U_p/E_{j-1})^\lambda].
\end{align}
The constants are independent of the random choices. Full restart prevents failed attempts from accumulating their enlarged supports.

\emph{Frequency width and total sample count.}
Every marking step adds only nearest neighbors of the current set. Starting from $\{\bszero\}$, each index encountered at stage $j$ therefore has $\ell_1$ norm at most $jK$. Deletion does not increase this bound, and a restart returns to the stage input. Hence every reconstruction set has coordinate width at most $2jK$. The finite element equation and Parseval's identity also give
\[  E_0=\frac{\|q|_{V_h}\|_{V_h^*}}{a_{\min}} \le\chi\|u_{s,h}\|\le\chi U_p.  \]
Thus $U_p/E_{j-1}\ge2^{j-1}/\chi$ and $j\le C[1+(U_p/E_{j-1})^\lambda]$. Combining this observation and \eqref{eq:allsize} with \cref{lem:prob_bound_covering}, each reconstruction at stage $j$ uses at most
\[  C[1+(U_p/E_{j-1})^\lambda] \log(2+U_p/E_{j-1})  \]
samples. The factors $B$ and $K$ depend only on the ellipticity ratio, and the conditional expected number of attempts is at most two.

If $J$ is the last stage, then $E_J\le\varepsilon_v<E_{J-1}$. Summing the stage costs, using the geometric progression $E_j=2^{-j}E_0$ and $E_0\le\chi U_p$, gives
\[  \EE N_\varepsilon \le C[1+(U_p/\varepsilon_v)^\lambda] \log(2+U_p/\varepsilon_v).  \]
Since $\varepsilon_v=\varepsilon/c_D$, this proves \eqref{eq:maincost}.
The bound \eqref{eq:Lambda} follows from \eqref{eq:bridge}, and its
uniformity in $s$ and $h$ follows from \cref{thm:uniformCs}.
\end{proof}

%%%%%%%%%%%%%%%%%%%%%%%%%%%%%%%%%%%%%%%%%%%%%%%%%%
\subsection{Total error and comparison with kernel interpolation}
\label{subsec:total}

To obtain total error bounds, we combine the parameter approximation estimates with the dimension truncation and finite element estimates of \cite[Theorems~4.1 and~4.3]{KKKNS22}.

\begin{theorem}\label{thm:discretization}
Under \cref{ass:A1,ass:A2,ass:A3,ass:A5}, we have
\begin{align}\label{eq:trunc}
 \|u-u_s\|_{L_2(D\times U)}\le C s^{-r_p}\|q\|_{V^*},\qquad r_p=1/p-1/2.
\end{align}
If, in addition, \cref{ass:A4,ass:A6} hold, $q\in L_2(D)$, and $V_h$ consists of continuous piecewise linear functions on uniformly refined shape-regular simplicial meshes, then
\begin{align}\label{eq:fe}
 \sup_{\bsy\in U_s} \|u_s(\cdot,\bsy)-u_{s,h}(\cdot,\bsy)\|_{L_2(D)}\le Ch^2\|q\|_{L_2(D)}.
\end{align}
The constants are independent of $s$, $h$, and $q$.
\end{theorem}

\begin{proof}
The first bound follows from \cite[Theorem~4.1]{KKKNS22}, since $\sin(2\pi y)/\sqrt{6}$ is bounded and has zero mean. The second follows from \cite[Theorem~4.3]{KKKNS22} with $t=1$: \cref{ass:A2,ass:A4} give uniform ellipticity and $W^{1,\infty}(D)$ bounds, and \cref{ass:A6} gives the required spatial regularity.
\end{proof}

These estimates give the following total error bounds for the prescribed SPOD implementation and the adaptive implementation.

\begin{corollary}\label{cor:total}
Under \crefrange{ass:A1}{ass:A6}, together with $q\in L_2(D)$, and the finite element mesh assumptions of \cref{thm:discretization}, with the SPOD weights and parameters in \eqref{eq:SPOD} and \eqref{eq:pchoice}, the prescribed approximation
$u^{\mathrm{pre}}_{s,h,N}$ satisfies, for every accepted collection,
\begin{align*}
 \left(\EE_{\bsDelta_1}\|u-u^{\mathrm{pre}}_{s,h,N}\|_{L_2(D\times U)}^2\right)^{1/2} \le C\left[\left(s^{-r_p}+\frac{\log(eN)^{r_p+1/2}}{N^{r_p}}\right)\|q\|_{V^*}+h^2\|q\|_{L_2(D)}\right].
\end{align*}
The adaptive output of \cref{thm:main} satisfies, almost surely,
\begin{align*}
 \|u-u^{\mathrm{ad}}_{s,h,\varepsilon}\|_{L_2(D\times U)}
 \le C\left[s^{-r_p}\|q\|_{V^*}
            +h^2\|q\|_{L_2(D)}\right]+\varepsilon.
\end{align*}
The constants are independent of $s$, $h$, $N$, $\varepsilon$, and $q$.
\end{corollary}

\begin{proof}
Extend the approximations to $U$ independently of the remaining coordinates. For either approximation $v_h$, write $u-v_h=(u-u_s)+(u_s-u_{s,h})+(u_{s,h}-v_h)$. Minkowski's inequality, the dimension truncation and finite element bounds, and the corresponding parameter approximation estimate give the assertions.
\end{proof}

For comparison, let $N$ be prime and let $u^{\rK}_{s,h,N}$ be the periodic kernel interpolant on a single rank-1 lattice with the SPOD weights of \cite{KKKNS22}. The generating vector is constructed by the fast component-by-component algorithm for approximation \cite{CKNS21}. Under the same spatial and summability assumptions, \cite[Theorem~4.8]{KKKNS22} gives
\[
 \|u-u^{\mathrm K}_{s,h,N}\|_{L_2(D\times U)}\le C\left[
    \left(s^{-r_p}+N^{-r_p/2}\right)\|q\|_{V^*}
       +h^2\|q\|_{L_2(D)}
 \right].
\]
The normalization relations in \cref{subsec:korobov} identify the underlying function spaces; the weights are optimized separately for the two methods. The guaranteed parameter exponent is $r_p/2$ for this deterministic bound and $r_p$, up to a logarithmic factor, for the prescribed multiple lattice RMS bound. The adaptive result instead quantifies the expected number of samples needed to reach a certified tolerance, and excludes residual evaluation from that sample count.

These guarantees do not determine the convergence curve of an individual PDE solution. The lower bounds of \cite{BKUV17} apply to worst-case recovery from a single rank-1 lattice on the relevant function-space unit ball. A union of rank-1 lattices has a different sampling structure, and the adaptive implementation also uses the PDE operators. Moreover, \cite[Corollary~4]{SK25} shows that kernel interpolation can attain a doubled $L_2$ convergence exponent when the target belongs to an appropriately smoother weighted space. The resulting bound involves the stronger target norm, which need not be uniformly bounded in $s$. These distinctions are relevant when comparing the theoretical rates with numerical results.

%%%%%%%%%%%%%%%%%%%%%%%%%%%%%%%%%%%%%%%%%%%%%%%%%%
%%%%%%%%%%%%%%%%%%%%%%%%%%%%%%%%%%%%%%%%%%%%%%%%%%
%%%%%%%%%%%%%%%%%%%%%%%%%%%%%%%%%%%%%%%%%%%%%%%%%%
\section{Numerical experiments}\label{sec:experiments}

%%%%%%%%%%%%%%%%%%%%%%%%%%%%%%%%%%%%%%%%%%%%%%%%%%
\subsection{Problem setting}
Following \cite[Section~6]{KKKNS22}, we take $D=(0,1)^2$, homogeneous Dirichlet conditions, $q(\bsx)=x_2$, and
\[
 a_s(\bsx,\bsy)=1+\frac{c}{\sqrt{6}}\sum_{j=1}^s j^{-\theta}
 \sin(2\pi y_j)\sin(j\pi x_1)\sin(j\pi x_2).
\]
We use $s\in\{10,100\}$, $\theta=1.2$, $c\in\{0.2,0.36,0.4\}$, and $p=10/11$ for the weight constructions. The spatial discretization uses continuous piecewise linear elements on a $32\times32$ square grid, with each square divided along its lower-left--upper-right diagonal. Thus, $h=2^{-5}$ and there are $31^2=961$ interior unknowns. All approximation methods and reference solutions use the same finite element discretization and assembly procedure. Spatial $L_2(D)$ errors are evaluated using the consistent finite element mass matrix. Element averages of the diffusion coefficient are computed by an $18\times18$ tensor-product Gauss--Legendre rule after a Duffy transformation. Increasing the rule to $24\times24$ points changed the unweighted sine-mode averages by less than $5\times10^{-15}$ over all elements and all modes used in the experiments.

The following experiments assess parameter approximation of the assembled finite element solution map for fixed $s$ and $h$. The coefficient amplitudes satisfy \cref{ass:A3} for $p=10/11$, since $1.2p=12/11>1$. The infinite coefficient family does not satisfy \cref{ass:A4}, which is used for the spatial error analysis.

We compare the prescribed and adaptive implementations with the single-lattice kernel interpolation of \cite{KKKNS22}, denoted by Kernel in the figures. The prescribed implementation uses the SPOD weights derived in \cref{sec:error_analysis}, with $\alpha=1$ and $\lambda=5/3$. Kernel uses the weights in \cite[equation~(40)]{KKKNS22}, with $\sigma=1$, $\alpha_{\rK}=2$, and $\lambda_{\rK}=5/6$, and the approximation-CBC construction of \cite{CKNS21}. Both multiple-lattice implementations use $c_{\mathrm{lat}}=4$, $\delta=1/2$, and first-eligible frequency assignment. The prescribed implementation uses $B=1$, while the adaptive implementation uses a budget-limited version of  \cref{alg:adaptive} with $\varepsilon=10^{-8}$ and $c_D=1/(\pi\sqrt{2})$. Energy and residual dual norms are evaluated using the unit-diffusion stiffness matrix. A roundoff guard of $10^{-12}\|q|_{V_h}\|_{V_h^*}$ is added to the computed dual residual norm before division by $a_{\min}$.

The allowed PDE-sampling budgets are $N\in\{127,509,2039,8191,49999\}$. Kernel uses exactly $N$ samples. For the prescribed implementation, a doubling search followed by 24 bisections selects a complete weighted hyperbolic cross whose reconstruction fits within the budget, without using solution values. The adaptive implementation charges all completed reconstructions, including unaccepted updates, and returns the last accepted approximation available within the budget. Residual computations and validation solves are excluded from this sampling count.

The prescribed implementation is repeated with four independent common shifts of one accepted lattice collection, and the adaptive implementation with four independent runs. Validation uses four independently and uniformly shifted copies of the complete $N$-point Kernel lattice. Within each figure and each parameter setting, all methods share these validation points at each budget. We report the square root of the mean squared $L_2(D)$ error over the validation points and, for the multiple-lattice methods, the four repetitions. Error bars show one estimated delta-method standard error across validation shifts for Kernel and across algorithm repetitions for the multiple-lattice methods, conditional on the other random choices.

%%%%%%%%%%%%%%%%%%%%%%%%%%%%%%%%%%%%%%%%%%%%%%%%%%
\subsection{Results}

\begin{figure}[tbp]
 \centering
 \includegraphics[width=0.7\textwidth]{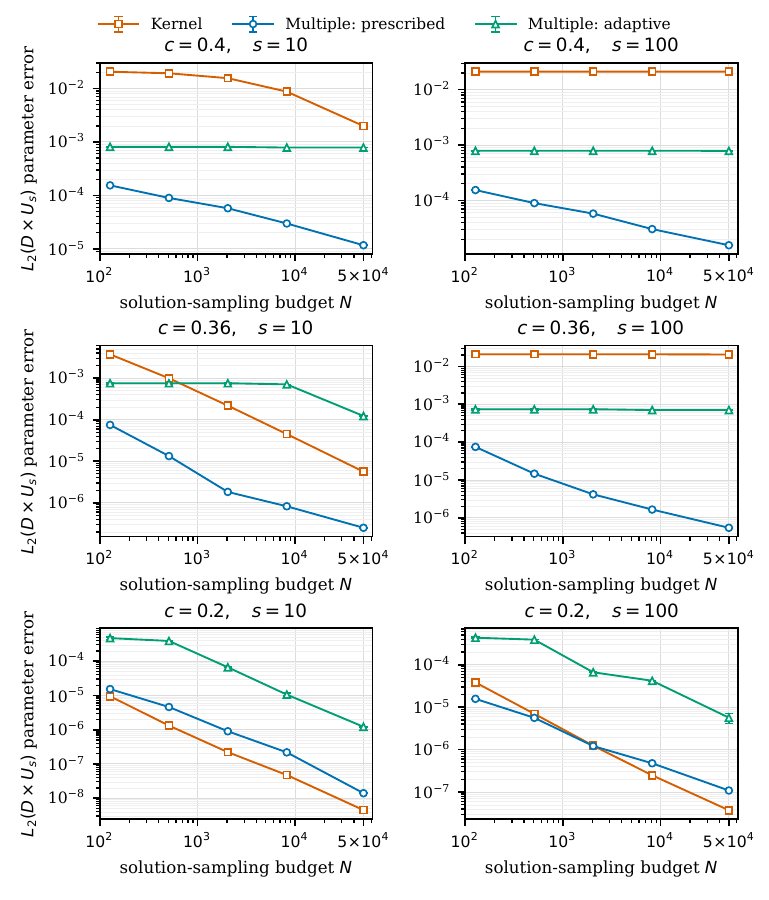}
 \caption{Comparison of the three methods using the triangle-inequality bounds \eqref{eq:experiment_triangle_bounds}. The horizontal axis is the allowed PDE-sampling budget; the vertical axis is the estimated root-mean-square $L_2(D\times U_s)$ parameter approximation error. Error bars are described in the problem setting.}
 \label{fig:matched_three_methods}
\end{figure}

We first use the dimension-independent bounds obtained by the triangle inequality,
\begin{align}\label{eq:experiment_triangle_bounds}
 a_{\min}^{\mathrm{tri}}=1-\frac{c}{\sqrt{6}}\zeta(1.2),
 \qquad
 a_{\max}^{\mathrm{tri}}=1+\frac{c}{\sqrt{6}}\zeta(1.2),
\end{align}
in all three methods. \Cref{fig:matched_three_methods} shows that the prescribed implementation gives decreasing errors in all six cases and remains more accurate than the adaptive implementation. At $c=0.4$, the adaptive errors are nearly constant over the available budgets. For $c=0.36$, appreciable improvement appears only at the largest budget for $s=10$, whereas $c=0.2$ gives clear error reduction in both dimensions. Kernel also behaves differently across the cases: its error is nearly constant for $s=100$ and $c\in\{0.36,0.4\}$, but it attains the smallest endpoint errors for $c=0.2$. These observations motivate a closer examination of the ellipticity information supplied to the methods.

The spatial sine factors allow a sharper estimate. Indeed,
\begin{align}\label{eq:experiment_spatial_envelope}
 \sum_{j\ge1}j^{-1.2}
 \left|\sin(j\pi x_1)\sin(j\pi x_2)\right|
 \le (1-2^{-1.2})\zeta(1.2).
\end{align}
To verify this, summing the geometric series gives, for $0<r<1$ and $x\in[0,1]$,
\[ \sum_{j\ge1}r^j\sin^2(j\pi x) = \frac{r(1+r)\sin^2(\pi x)}{(1-r)((1-r)^2+4r\sin^2(\pi x))}\le\frac{r}{1-r^2} = \sum_{\ell\ge0}r^{2\ell+1}.\]
Setting $r=e^{-t}$ and integrating against $t^{0.2}/\Gamma(1.2)$ on $(0,\infty)$ yields the corresponding bound with weights $j^{-1.2}$. Applying $2|ab|\le a^2+b^2$ then proves \eqref{eq:experiment_spatial_envelope}. Every finite partial sum satisfies the same bound. Hence we may use
\begin{align}\label{eq:experiment_sharper_bounds}
 a_{\min}^{\mathrm{sp}}=1-\frac{c}{\sqrt{6}}(1-2^{-1.2})\zeta(1.2),
 \qquad
 a_{\max}^{\mathrm{sp}}=2-a_{\min}^{\mathrm{sp}}.
\end{align}
These bounds also apply to the assembled operators because the coefficient quadrature uses positive weights and integrates constants exactly. Note that the comparison here uses bounds uniform in $s$; for fixed $s$, finite-sum bounds can be sharper.

For $c=0.4$, replacing \eqref{eq:experiment_triangle_bounds} by \eqref{eq:experiment_sharper_bounds} increases $a_{\min}$ from approximately $0.08690$ to $0.48435$. The adaptive parameters $(B,K)$ change from $(22,249)$ to $(3,27)$; marking, residual normalization, and the stage levels also change through the prescribed formulas. For the other two methods, the dependence of the regularity-based weights on $a_{\min}$ changes the prescribed Fourier index set and the kernel and its CBC lattice, respectively. The PDE, spatial discretization, summability exponent, and smoothness parameters remain fixed.

\begin{figure}[tbp]
 \centering
 \includegraphics[width=0.9\textwidth]{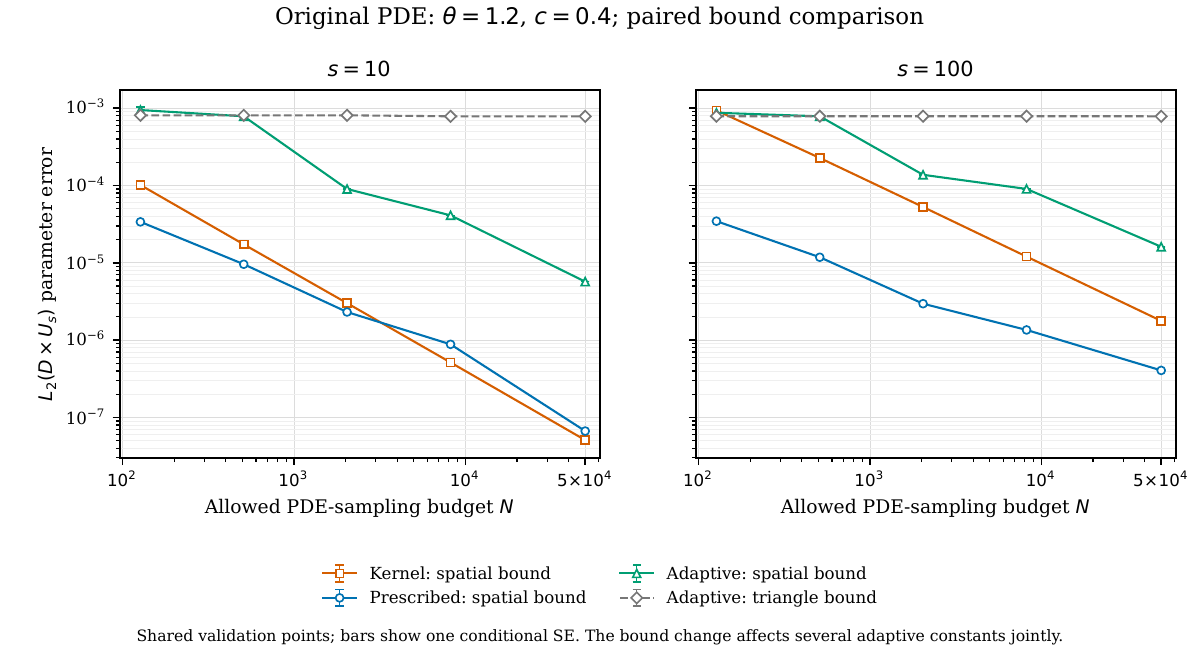}
 \caption{Effect of the ellipticity bounds for the coefficient field with $c=0.4$. The three solid curves use \eqref{eq:experiment_sharper_bounds}; the dashed curve shows the adaptive results using \eqref{eq:experiment_triangle_bounds}. All approximations are evaluated on common validation points. Budgets and error bars have the same meaning as in \cref{fig:matched_three_methods}.}
 \label{fig:sharp_bound_comparison}
\end{figure}

\Cref{fig:sharp_bound_comparison} compares the three methods using the sharper bounds and includes the adaptive results using the original bounds, evaluated on the same validation points. At $N=49999$, the sharper bounds reduce the adaptive errors from approximately $7.86\times10^{-4}$ to $5.71\times10^{-6}$ for $s=10$, and from $7.86\times10^{-4}$ to $1.61\times10^{-5}$ for $s=100$. These are reductions by factors of approximately $138$ and $49$ at the same allowed budget. The adaptive errors nevertheless remain larger than those of the prescribed implementation. All adaptive runs in both figures terminate because the next reconstruction would exceed the sampling cap; their final computed certificates remain above $\varepsilon=10^{-8}$. Kernel also improves substantially with the sharper bounds. The earlier plateau does not require an ill-conditioned interpolation system: for example, its matrix has condition number approximately one when $c=0.4$, $s=100$, and $N=49999$ under the original bounds. Conversely, rapid decay for an individual solution does not contradict the worst-case sampling bounds \cite{BKUV17}; see also \cite{SK25} for improved kernel estimates under additional regularity.

%%%%%%%%%%%%%%%%%%%%%%%%%%%%%%%%%%%%%%%%%%%%%%%%%%
%%%%%%%%%%%%%%%%%%%%%%%%%%%%%%%%%%%%%%%%%%%%%%%%%%
\section{Concluding remarks}\label{sec:conclusions}
We studied two implementations of multiple lattice-based approximation for elliptic PDEs with periodic random coefficients. The prescribed implementation uses regularity-based weighted hyperbolic crosses to obtain dimension-independent root-mean-square error bounds. The residual-based adaptive implementation selects Fourier frequencies and certifies the parameter approximation error using finite element operators and ellipticity bounds. A conditional reconstruction estimate, obtained by averaging over accepted lattice collections, is a key ingredient in proving a dimension-independent expected sampling bound without prescribing regularity parameters in the algorithm. The experiments show that sharper ellipticity bounds improve all three methods, while the prescribed implementation remains more accurate than the adaptive implementation at the tested budgets.

As noted in Remark~\ref{rem:Richardson}, direct residual updates provide an alternative in the present model without requiring parameter-dependent PDE solves. A detailed analysis of the total computational cost of this alternative and a numerical comparison with the sampling-based approach are left for future work.

%%%%%%%%%%%%%%%%%%%%%%%%%%%%%%%%%%%%%%%%%%%%%%%%%%
%%%%%%%%%%%%%%%%%%%%%%%%%%%%%%%%%%%%%%%%%%%%%%%%%%
\section*{Declarations}
The authors used ChatGPT Pro for language editing and proofreading, mathematical discussions and feedback on the manuscript, and assistance with numerical implementation. The second author acknowledges OpenAI for providing access to ChatGPT through the ChatGPT for Academic Researchers program. The authors assume responsibility for all content. 

\bibliographystyle{siamplain}
\bibliography{ref}
\end{document}